\documentclass[11pt]{amsart}
\usepackage{amsmath,amssymb,txfonts,mathtools}
\usepackage{enumitem,microtype,needspace}
\usepackage[colorlinks=true,linkcolor=blue,citecolor=blue,urlcolor=blue]{hyperref}
\usepackage[nameinlink,capitalise,noabbrev]{cleveref}
\allowdisplaybreaks[1]
\numberwithin{equation}{section}
\theoremstyle{plain}
\newtheorem{theorem}{Theorem}[section]
\newtheorem{proposition}[theorem]{Proposition}
\newtheorem{lemma}[theorem]{Lemma}

\newcommand{\Ric}{\operatorname{Ric}}

\newcommand{\Vol}{\operatorname{Vol}}
\newcommand{\dd}{\,\mathrm d}

\crefname{theorem}{Theorem}{Theorems}
\crefname{proposition}{Proposition}{Propositions}
\crefname{lemma}{Lemma}{Lemmas}
\crefname{corollary}{Corollary}{Corollaries}
\crefname{definition}{Definition}{Definitions}
\hypersetup{pdftitle={Integral of scalar curvature under volume non-collapse}}
\begin{document}

\title[Integral of scalar curvature]{Integral of scalar curvature under volume non-collapse}
\author{Guoyi Xu}
\address{Guoyi Xu\\ Department of Mathematical Sciences\\Tsinghua University, Beijing\\P. R. China}
\email{guoyixu@tsinghua.edu.cn}
\date{\today}

\begin{abstract}
Let $M^n$ be a complete Riemannian manifold of dimension $n\ge3$ with nonnegative Ricci curvature on $B_p(2)$. We bound the scalar curvature integral on $B_p(1)$ in terms of $n$ and a positive lower bound for the volume of $B_p(1)$. 
\end{abstract}
\thanks{The author was partially supported by NSFC 12671071.}
\maketitle
\tableofcontents

\section{Introduction}
We write $R=\operatorname{tr}_g\Ric$ for scalar curvature, $B_p(r)$ for an open metric ball, $\omega_n$ for the volume of the Euclidean unit ball and $\Theta_p(r)=\Vol B_p(r)/(\omega_n r^n)$. Manifolds are smooth, complete and without boundary.

\begin{theorem}\label{main:thm}
Let $n\ge3$ and $v>0$. There exists $C(n,v)<\infty$ such that if an $n$-dimensional Riemannian manifold satisfies
\begin{align}
 \Ric\ge0\quad\text{on }B_p(2),\qquad \Vol B_p(1)\ge v,\nonumber
\end{align}
then
\begin{align}
 \int_{B_p(1)}R\dd V\le C(n,v).\nonumber
\end{align}
\end{theorem}

At radius $r$ the hypotheses $\Vol B_p(r)\ge vr^n$ and $\Ric\ge0$ on $B_p(2r)$ give $\int_{B_p(r)}R\dd V\le C(n,v)r^{n-2}$ by applying the theorem to $r^{-2}g$. In dimension three the bound is linear in $r$.

We next quantify the improvement in the interior as the volume ratio tends to one.

\begin{theorem}\label{main:interior}
Let $n\ge3$, $r>0$ and $0<\alpha\le1$. If $\Ric\ge0$ on $B_p(2r)$ and $\Vol B_p(r)\ge vr^n$ for some $v>0$, then
\begin{align}
 r^{2-n}\int_{B_p(\alpha r)}\left(1-\frac{d(p,x)}r\right)^{(n+1)/2} R(x)\dd V_x\le C(n,v)\alpha^{n-2}\big(1-\Theta_p(r)\big).\label{main:weighted}
\end{align}
For $0<\alpha<1$ this gives
\begin{align}
 r^{2-n}\int_{B_p(\alpha r)}R\dd V\le\frac{C(n,v)\alpha^{n-2}}{(1-\alpha)^{(n+1)/2}}\big(1-\Theta_p(r)\big).\label{main:deficit}
\end{align}
There exists $\epsilon_*(n)>0$ such that for $0<\alpha<1$ both bounds hold with $C(n)$ assuming only $\Ric\ge0$ on $B_p(r)$ and $1-\Theta_p(r)\le\epsilon_*(n)(1-\alpha)^n$.
\end{theorem}

Yau \cite[Problem 9, p.~278]{Yau} asked about the asymptotic growth of curvature integrals under nonnegative Ricci curvature. In a local version with a volume lower bound, Naber \cite[Conjecture 2.18]{Na} asks for an upper bound for the scalar integral under a general lower Ricci bound. Theorem~\ref{main:thm} proves the nonnegative case with the curvature hypothesis imposed only on the double ball. Since $|\Ric|\le R\le\sqrt n\,|\Ric|$ under nonnegative Ricci curvature, it also gives an $L^1$ bound on $\Ric$.

For $0<q<1/2$, Smith \cite{Sm} proved local $L^q$ bounds under a lower Ricci bound even in the presence of collapse. Under noncollapse the estimates of Jiang and Naber cover $0<q<1$, as recorded in \cite[Theorem 2.17]{Na} and \cite[Theorem 5.15]{CM}. In the K\"ahler setting see Liu and Sz\'ekelyhidi \cite[Proposition 1.1]{LS} for the polarized case and Jiang and Liu \cite[Theorem 1.1]{JL} for the general noncollapsed case. The use of entropy differences in \cite{JL} motivates our estimate in terms of differences of volume ratios.

The dependence on volume is essential. Hao and Zhu \cite{HZ} and Xu \cite{Xu} constructed three-dimensional examples with unbounded normalized scalar integrals. Xu also gives compact collapsing examples.

\subsection*{Outline of the proof}
Write $m=n-2$. On balls of almost maximal volume we minimize the integral of $\sum_i(|\nabla^2u_i|^2+\Ric(\nabla u_i,\nabla u_i))$ among $n$ harmonic functions with mean Gram matrix $I$. The minimum \eqref{hp:energy} is intrinsic. We show that it controls the scalar integral on a smaller ball and that $E(B_o(1/8))\le C(n)(1-\Theta_o(1))$ under the hypotheses of Theorem~\ref{hp:thm}. In Lemma~\ref{pre:limit} of Section~\ref{prelim} we move the center along a geodesic while shrinking the ball at unit speed. This controls the errors in the Poisson replacements of squared distances from several points. In Section~\ref{hp:sect} we compare the gradients of a given harmonic tuple with those of a minimizing tuple. Harmonic extension of their mixed inner products gives the oscillation estimate \eqref{hp:decay} at each scale. In harmonic coordinates the levels of the first $m$ components are surfaces. Following the use of harmonic levels by Stern \cite{St}, we integrate the Gauss equation on these surfaces. The polar decomposition of the last two tangential gradients gives a frame in which the factor from differentiating the cutoff cancels the denominator of the connection form. Combining this identity with the divergence formula of Section~\ref{gn:section} for the normal sectional curvatures gives Proposition~\ref{gs:prop}. Its weight, the $m$-dimensional Jacobian, may be small on a set carrying most of the scalar integral.

Theorem~\ref{loc:thm} removes the weight by comparison with the minimum in \eqref{hp:energy}. If the ratio of scalar integral to energy is large, we divide the scalar curvature measure by the supremum of this ratio. On a suitable region we then find $m$ new harmonic functions whose energy is small compared with the rescaled measure of the region. Two linear combinations of the original functions complete them to a tuple with identity mean Gram matrix. The weighted estimate forces the least eigenvalue of the Gram matrix of the $m$ functions to be small on most of the rescaled measure. The summation in Section~\ref{tr:section} bounds the average variation of the matrix and rules this out. Here we use the completion of $n-1$ harmonic directions in Section~\ref{nm:section}.

In Section~\ref{vh:sec}, Proposition~\ref{vh:main} estimates the scalar integral by differences of volume ratios at $n-1$ points. The missing Ricci contraction is recovered by integrating a divergence identity for a vector field orthogonal to the gradients of the squared distance replacements. Finally, in Section~\ref{global} we select points where the volume ratios vary little over a range of scales. Lemma~\ref{p:parity} and the summation in Section~\ref{tr:section} imply that $m$ harmonic functions approximately preserve distances on a large subset at these scales. For each point of $\mathbb R^m$ we choose a single center for the volume ratios at all scales. Integration over $\mathbb R^m$ then bounds the sum of their differences.

In Section~\ref{wave:section} we prove Theorem~\ref{main:interior}. The volume deficit as a function of the center and radius satisfies a wave inequality. Testing it against a Newton kernel gives \eqref{wave:mean}, which allows us to integrate the local bounds from Theorems~\ref{loc:thm} and~\ref{main:thm} up to the boundary. The comparison \eqref{hp:leading} and the small ball estimate \eqref{hp:asymptotic} identify the leading coefficient of the variational bound.

\section{Volume comparison and local estimates}\label{prelim}
Write $d_y=d(y,\cdot)$. We take $\Delta=\operatorname{div}\nabla$. The letter $C$ denotes positive constants which may increase from line to line. We specify their dependence in each estimate. We use operator norms for differentials of maps and their inverses, the induced exterior power norms for forms, and Hilbert--Schmidt norms for matrices and other tensors unless specified otherwise.

\subsection{Estimates on balls}
Let $B=B_x(r)$ and suppose $\Ric\ge0$ on $2B=B_x(2r)$. We use Bishop--Gromov comparison and its polar form. If $J_y(s,\theta)$ is the polar volume density, $s^{1-n}J_y(s,\theta)$ is nonincreasing before the cut time along a ray on which $\Ric\ge0$. In particular for $f=d_y^2/2$,
\begin{align}
 \sigma_y=n\,dV-\Delta f\ge0,\qquad \sigma_y(B_y(s))=-\omega_n s^{n+1}\Theta_y'(s)\quad\text{for a.e. }s.\label{pre:mass}
\end{align}
These statements hold on balls about $y$ in the region of comparison. For the sign at cut points, integrate $-\int s\,\partial_s\zeta\,J_y\,ds\,d\theta$ by parts up to the cut time for a nonnegative compactly supported test. The endpoint term is nonpositive and $(sJ_y)'\le nJ_y$ on the segment. This proves the measure inequality, also on any open set for which the minimizing segments from $y$ stay in the comparison region.

For a smooth function $H$ on a neighborhood of the balls in use put
\begin{align}
 F_s(H)=\frac{1}{\omega_n s^n}\int_{B_y(s)}H\dd V,\qquad F_0(H)=H(y).\nonumber
\end{align}
The center $y$ is implicit. These averages are continuous in the center and radius by zero volume of spheres and smoothness. On positive compact radius intervals they are absolutely continuous in $s$. With $f=d_y^2/2$ and $\sigma_y$ as in \eqref{pre:mass}, for almost every $s$,
\begin{align}
 \omega_n s^{n+1}\frac d{ds}F_s(H)=\int_{B_y(s)}\tfrac12(s^2-d_y^2)\Delta H\dd V-\int_{B_y(s)}H\dd\sigma_y.\label{loc:derivative}
\end{align}
Indeed test $\Delta f$ against $H$ times the radial function which is one through $s$ and decreases linearly to zero over $[s,s+\varepsilon]$. By coarea and differentiation in the radius, as $\varepsilon\downarrow0$ we obtain
\begin{align}
 \int_{B_y(s)}H\,\Delta f=s\frac d{ds}\int_{B_y(s)}H\dd V-\int_{B_y(s)}\langle\nabla H,\nabla f\rangle\dd V.\nonumber
\end{align}
This holds at Lebesgue points of the spherical integral with $\sigma_y(\partial B_y(s))=0$, hence almost everywhere. Test $\Delta H$ against $(s^2-d_y^2)_+/2$ to identify the last integral. These Lipschitz tests follow by uniform and $H^1$ approximation. Taking $H=1$ proves the derivative in \eqref{pre:mass} and gives, by integration,
\begin{align}
 \int_a^b\frac{\sigma_y(B_y(s))}{\omega_n s^{n+1}}\dd s=\Theta_y(a)-\Theta_y(b),\qquad \Theta_y(0)=1.\label{loc:volume}
\end{align}

For a nonnegative Borel function $F$ the segment inequality of Cheeger and Colding \cite{CC} takes the following form.
\begin{align}
 \int_{B\times B}\int_{[z,z']} F\dd s\dd V_z\dd V_{z'}\le 2^{n+1}r\,\Vol B\int_{2B}F\dd V.\label{pre:segment}
\end{align}
The segment joining $z,z'$ stays in $2B$ by the triangle inequality, and cut pairs have product volume zero. On its half farther from $z$ fix $z$ and move $z'$ to the point at fraction $t\in[1/2,1]$ from $z$. This map is injective off the cut locus with volume Jacobian at least $t^n$ by polar comparison. Use $ds\le2r\,dt$, then reverse the endpoints. Applied to $|\nabla u|$ or $|\nabla u|^2$, this proves
\begin{align}
 \int_B |u-u_B|^q\dd V\le C(n) r^q\int_{2B}|\nabla u|^q\dd V,\quad q=1,2,\qquad u_B=\fint_B u\dd V,\label{pre:poin}
\end{align}
by averaging endpoint differences and using Cauchy--Schwarz for $q=2$. Here $\fint$ denotes the volume average.

For $q=2$ one can use $B$ in place of $2B$ on the right. For almost every $z\in B$ let $z_t$ be the point at fraction $t$ along the segment from $x$. Then
\begin{align}
 |u(z)-u(z_{1/2})|^2\le r^2\int_{1/2}^1|\nabla u|^2(z_t)\dd t.\nonumber
\end{align}
The Jacobian bound gives an integral at most $C r^2\int_B|\nabla u|^2\dd V$. Compare $u(z_{1/2})$ to the mean on $B_x(r/2)$ by the same change of variables and \eqref{pre:poin} at radius $r/2$. Minimizing over constants proves the assertion. Both inequalities extend to Sobolev functions by approximation.

We give the local Sobolev and mean value inequalities in the form needed here, cf.~\cite[pp.~420, 423, 425]{SC}.
\begin{align}
 \left(\fint_B |u|^{2n/(n-2)}\dd V\right)^{(n-2)/n} &\le C(n)\fint_B (r^2|\nabla u|^2+u^2)\dd V \quad(u\in H^1_0(B)),\label{pre:sob}\\
 \sup_{B_x(r/2)}u&\le C(n)\fint_B u\dd V \quad(u\ge0,\ \Delta u\ge0\text{ on }B).\label{pre:mean}
\end{align}
In \eqref{pre:mean} we use smooth subharmonic functions and their positive parts. For \eqref{pre:sob} extend $u\in C_c^\infty(B)$ by zero. For $y\in B$ and $s\le r$ we have $\Vol B_y(s)\ge c(n)(s/r)^n\Vol B$. Indeed $B_y(r)$ contains the ball of radius $r/2$ at the midpoint of $x,y$, whose double contains $B_x(r/2)$. Compare first at the midpoint, then at $x$ and $y$. Put
\begin{align}
 G=|\nabla u|,\qquad A=\left(\fint_B G^2\dd V\right)^{1/2},\qquad MG(y)=\sup_{0<s\le r/8}\fint_{B_y(s)}G\dd V.\nonumber
\end{align}
For $\lambda>0$ cover $\{y\in B:MG(y)>\lambda\}$ by fivefold enlargements of disjoint balls with means greater than $\lambda$. Such balls are obtained by taking maximal disjoint families in successive dyadic radius ranges, retaining all earlier balls. Comparison and integration of $G$ on $\{G>\lambda/2\}$ give
\begin{align}
 \Vol\{y\in B:MG(y)>\lambda\}\le\frac{2\cdot5^n}{\lambda}\int_{G>\lambda/2}G\dd V.\nonumber
\end{align}
Integrating against $2\lambda\dd\lambda$ yields $\int_B (MG)^2\dd V\le C\int_B G^2\dd V$. Telescope the means of $u$ on $B_y(s_j)$, where $s_j=2^{-j}r/16$. By \eqref{pre:poin} for $q=1$, doubling and Cauchy--Schwarz,
\begin{align}
 |u(y)-u_{B_y(s_0)}|&\le C\sum_{j\ge0}s_j\min\{MG(y),A(r/s_j)^{n/2}\}\nonumber\\
 &\le C r A^{2/n}MG(y)^{1-2/n}.\nonumber
\end{align}
For the second inequality split the geometric sums at $s_j=r(A/MG(y))^{2/n}$ when $MG(y)>0$. The initial mean is bounded by $C(\fint_B u^2\dd V)^{1/2}$. Taking the $L^{2n/(n-2)}$ mean and using the bound for $MG$ proves \eqref{pre:sob} by density.

For smooth $u\ge0$ with $\Delta u\ge0$, testing with $\zeta^2u^{p-1}$ for $p\ge2$ gives
\begin{align}
 \int|\nabla(\zeta u^{p/2})|^2\dd V\le 10\int u^p|\nabla\zeta|^2\dd V.\nonumber
\end{align}
Indeed $(p-1)\|\zeta u^{(p-2)/2}\nabla u\|_2\le2\|u^{p/2}\nabla\zeta\|_2$. For $1/2\le a<b\le3/4$ use successive cutoffs between radii $r(a+(b-a)2^{-j})$ and $r(a+(b-a)2^{-j-1})$ with gradients bounded by $2^{j+1}/(r(b-a))$. With $p_j=2(n/(n-2))^j$, \eqref{pre:sob} bounds the $L^{p_{j+1}}$ norm on the smaller ball by $(C(n)4^j/(b-a)^2)^{1/p_j}$ times the $L^{p_j}$ norm on the larger, both for the measure $dV/\Vol B$. Since $\sum_j1/p_j=n/4$ and $\sum_j j/p_j<\infty$, we obtain for $S(a)=\sup_{B_x(ar)}u$ and $0<\varepsilon<1$,
\begin{align}
 S(a)&\le C(n)(b-a)^{-n/2}\left(S(b)\fint_B u\dd V\right)^{1/2}\nonumber\\
 &\le\varepsilon S(b)+C(n)\varepsilon^{-1}(b-a)^{-n}\fint_B u\dd V.\nonumber
\end{align}
Iterate at radii $a_j=3/4-2^{-j-2}$ with $\varepsilon=2^{-n-1}$. Since $S(3/4)<\infty$, the remainder tends to zero, giving \eqref{pre:mean}. Positive parts follow by smooth convex nondecreasing approximation.

For $0<a<b<2$ there is a smooth $0\le\zeta\le1$ equal to one on $B_x(ar)$ and supported in $B_x(br)$, with
\begin{align}
 r|\nabla\zeta|+r^2|\Delta\zeta|\le C(n,a,b).\label{pre:cut}
\end{align}
To construct the cutoff, rescale to $r=1$ and take a Lipschitz function of $d_x$ equal to one through radius $a+(b-a)/4$ and zero from radius $b-(b-a)/4$ on, linear in between. Approximate it uniformly within $1/32$ by a smooth $F$ on the closed double ball with $0\le F\le1$ and $|\nabla F|\le C(n,a,b)$. Indeed, mollify in finitely many coordinate neighborhoods in which metric and Euclidean lengths are within a factor of two, and combine by a smooth partition of unity. The local errors may be chosen small enough that their products with the gradients of the partition functions have total norm at most one.

On a smooth domain between the closed radius-$b$ ball and the double ball, solve $w-\varepsilon\Delta w=F$ with zero boundary data, using the whole component without boundary if necessary. The maximum principle gives $0\le w\le1$. At every $y\in B_x(b)$ comparison on a ball of fixed radius $\ell>0$ contained in the domain gives
\begin{align}
 \pm(w-F(y))\le C(d_y^2+4n\varepsilon)/\sqrt\varepsilon.\nonumber
\end{align}
Here one takes the domain to contain the ball of radius $(b+2)/2$ and $\ell<(2-b)/16$. In fact $1-\varepsilon\Delta$ applied to the right side is at least $C(d_y^2+2n\varepsilon)/\sqrt\varepsilon\ge |F-F(y)|$ by \eqref{pre:mass}, and the boundary comparison holds for all sufficiently small $\varepsilon$. Fix such an $\varepsilon=\varepsilon(n,a,b)$ so that $|w-F|\le1/16$ on $B_x(b)$. The equation bounds $|\Delta w|$. By Bochner,
\begin{align}
 \Delta|\nabla w|^2\ge\varepsilon^{-1}(|\nabla w|^2-\sup|\nabla F|^2).\nonumber
\end{align}
The positive part of the difference on the right is subharmonic. Testing the equation with $w$ times a squared Lipschitz cutoff on $B_y(2\ell)$ gives $\int_{B_y(\ell)}|\nabla w|^2\dd V\le C(\ell^{-2}+\varepsilon^{-1})\Vol B_y(2\ell)$ by Cauchy--Schwarz. Use \eqref{pre:mean} and comparison. Composing $w$ on $B_x(b)$ with a smooth function vanishing through $1/4$ and equal to one from $3/4$ on gives the desired cutoff by zero extension.

\subsection{Volume deficit under a change of center}
\begin{lemma}\label{pre:limit}
Suppose $\Ric\ge0$ on $B_o(1)$ and $d=d(o,y)<1$. Then
\begin{align}
 \omega_n s^n-\Vol B_y(s)&\le\omega_n(s+d)^n-\Vol B_o(s+d)\qquad(0<s\le1-d),\label{vol:move}\\
 1-\Theta_y(s)&\le\frac{1-\Theta_o(1)}{(1-d)^n}\qquad(0<s\le1-d).\label{vol:inside}
\end{align}
\end{lemma}

\begin{proof}
For $d>0$ join $o$ to $y$ by a unit speed minimizing segment $p(t)$, $0\le t\le d$, and take $\rho(t)=s+d-t$. For $0<\varepsilon<s$ choose a smooth nonincreasing function $\psi$ equal to one on $(-\infty,-\varepsilon]$ and zero on $[0,\infty)$. Put
\begin{align}
 E(t)=n\omega_n\int_0^\infty\psi(r-\rho(t))r^{n-1}\dd r-\int_M\psi(d_{p(t)}-\rho(t))\dd V.\nonumber
\end{align}
Differentiate the second integral at fixed spatial points. At each interior time, points equal to $p(t)$ or on its cut locus have volume zero. Elsewhere the derivative of distance is $-\langle p'(t),\theta\rangle$, with $\theta$ the initial direction to the point. Difference quotients of the integrand are bounded by $2\sup|\psi'|$ and supported in $\overline B_o(1)$. Thus we may differentiate under the integral and then use polar coordinates at $p(t)$. Extend the polar density $J_{p(t)}$ by zero beyond the cut time. Since $\int_{S_{p(t)}M}\theta\dd\theta=0$,
\begin{align}
 E'(t)&=\int_{S_{p(t)}M}\int_0^{\rho(t)}\psi'(r-\rho(t))(1-\langle p'(t),\theta\rangle)\nonumber\\
 &\hspace{33mm}\cdot\big(r^{n-1}-J_{p(t)}(r,\theta)\big)\dd r\dd\theta\le0.\nonumber
\end{align}
All radial segments used here lie in $B_o(1)$. Letting $\varepsilon\downarrow0$ in $E(d)\le E(0)$ gives \eqref{vol:move} by dominated convergence. For $d=0$ it is equality. Take $s=1-d$ and compare downwards at $y$ to obtain \eqref{vol:inside}.
\end{proof}

\subsection{Poisson replacement of squared distance}\label{pre:poisson}
We record the estimate in fixed units. Fix $0<a<b<b'<d$, a center $x$, a domain $B_x(b)\Subset\Omega\Subset B_x(b')$, and a point $q$ with $d(x,q)=d$. Suppose $\Ric\ge0$ on $B_x(\max\{2b',d+b'\})$ and $\Vol B_x(b')\ge v_0>0$. Let $y\in B_x(b')$, $f=d_y^2/2$ and $\sigma_y(\Omega)\le D\le1$. The constants depend only on $n,a,b,b',d,v_0$. Solve
\begin{align}
 \Delta H=n\quad\text{in }\Omega,\qquad H-f\in H^1_0(\Omega).\nonumber
\end{align}
Then $v=H-f$ satisfies $-C\le v\le0$ and
\begin{align}
 \int_\Omega\big(|v|+|\nabla v|^2+|\nabla v|\big)\dd V&\le C D,\label{vh:poisson}\\
 \sup_{B_x(a)}|\nabla H|&\le C,\nonumber\\
 \int_{B_x(a)}\big(|\nabla^2H-g|^2+\Ric(\nabla H,\nabla H)\big)\dd V&\le C D.\label{vh:hess}
\end{align}

First take $\Omega$ smooth. Then $\Delta v=\sigma_y$ with zero trace. For the lower barrier, $d-b'\le d_q\le d+b'$ on $\Omega$, and all the minimizing segments from $q$ to its points stay in $B_x(d+b')$. Comparison gives $\Delta d_q^{4-2n}\ge 2(n-2)^2 d_q^{2-2n}$ weakly. A fixed positive multiple minus a constant bounds $H$ from below. The same barrier with reversed sign bounds the zero boundary solution of $-\Delta w=1$ by $0\le w\le C$. Integration by parts gives
\begin{align}
 \int_\Omega (|v|+|\nabla v|^2)\dd V=\int_\Omega(w-v)\dd\sigma_y\le C D.\nonumber
\end{align}
Here the Dirichlet solutions with Lipschitz boundary values are continuous on the closure and in $H^1(\Omega)$. These zero-trace tests, including the truncations below, can be approximated uniformly and in $H^1_0$ by compactly supported smooth functions by first truncating away values of magnitude below a positive threshold and then smoothing.

For $D>0$, use the test function $\min(-v,k)$ with $k>0$ to obtain $\int_{\{|v|<k\}}|\nabla v|^2\dd V\le kD$. Apply \eqref{pre:sob} on $B_x(b')$ to this truncation extended by zero, using $\int\min(-v,k)^2\dd V\le k\int |v|\dd V$. Thus
\begin{align}
 k^2\Vol\{|v|\ge k\}^{(n-2)/n}\le CkD.\nonumber
\end{align}
Cauchy--Schwarz bounds the integral of $|\nabla v|$ on $|v|<D$ by $CD$, and on $2^jD\le|v|<2^{j+1}D$ by $CD\,2^{-j/(n-2)}$ for $j\ge0$. Summation proves \eqref{vh:poisson}. For $D=0$ we have $v=0$.

Since $\Delta H=n$, $|\nabla H|^2$ is subharmonic. Its integral is bounded by \eqref{vh:poisson} and $|\nabla f|\le2b'$. Apply \eqref{pre:mean} on interior balls to bound $|\nabla H|$ through radius $(a+b)/2$, using the volume lower bound and comparison along a finite chain of overlapping balls of fixed small radius from $x$ inside $B_x(2b')$. For a cutoff as in \eqref{pre:cut} supported there and equal to one on $B_x(a)$, Bochner gives
\begin{align}
 2\int\zeta\big(|\nabla^2H-g|^2+\Ric(\nabla H,\nabla H)\big)\dd V =\int (|\nabla H|^2-2H)\Delta\zeta\dd V\le CD.\nonumber
\end{align}
Since $|\nabla f|^2=2f$ almost everywhere, on the support of $\Delta\zeta$ we have
\begin{align}
 \big||\nabla H|^2-2H\big|\le (|\nabla H|+|\nabla f|)|\nabla v|+2|v|.\nonumber
\end{align}
Thus the last inequality uses the $L^1$ gradient estimate in \eqref{vh:poisson}. This proves \eqref{vh:hess}.

For a general domain, in particular a metric ball, exhaust $\Omega$ by increasing smooth subdomains containing $\overline B_x(b)$. Such an exhaustion follows by taking regular levels of a smooth exhaustion function. Extend the zero-boundary corrections $v_j$ by zero. For $k\ge j$ the difference $v_k-v_j$ is weakly harmonic on the $j$th domain, so
\begin{align}
 \|\nabla(v_k-v_j)\|_2^2=\|\nabla v_k\|_2^2-\|\nabla v_j\|_2^2.\nonumber
\end{align}
The norms on the right are bounded by \eqref{vh:poisson}. The Poincar\'e inequality for zero extensions on $B_x((b'+d)/2)$ gives convergence in $H^1_0(\Omega)$, since the extensions vanish on an open set of positive volume outside $\overline\Omega$. The limit solves the equation by compactly supported testing and is unique by testing differences. On compact subsets the convergence of the solutions is smooth by interior elliptic estimates applied to their harmonic differences. This passes all bounds to the limit. The same argument gives the bounded zero-boundary solution of $-\Delta w=1$ and the harmonic extension of smooth data defined near $\overline\Omega$. The solutions $w_j$ of $-\Delta w_j=1$ have Dirichlet integrals $\int w_j\dd V\le C\Vol\Omega$ by the barrier. For harmonic extensions the corrections have bounded Dirichlet integral by energy minimization. The maximum principle passes from the exhaustion in both cases.

\subsection{Squared distances from several points}\label{prep:centers}
We work on a fixed interior ball $U=B_x(\rho)$ as in Section~\ref{pre:poisson}, with $\rho<a$. For a point $p$ in $U$ at a fixed positive distance from its boundary, write $H_p$ for the replacement of $f_p=d_p^2/2$. Suppose $\sigma_p(\Omega)\le D\le1$. Constants may also depend on the fixed radii, the distance margin and the gradient bound below. We have
\begin{align}
 \sup_U |H_p-f_p|&\le C D^{1/(n+1)},\qquad \big\||\nabla H_p|^2-d_p^2\big\|_{L^2(U)}\le C\sqrt D.\label{p:eik}
\end{align}
Indeed the difference is bounded and has bounded gradient on $B_x(a)$. If its absolute value is $l>0$ at a point of $U$, it is at least $l/2$ on a ball of radius $cl$ there. This ball has volume at least $c' l^n$ by comparison, using the same interior volume bounds as above. Apply \eqref{vh:poisson}. The second estimate follows from $|\nabla f_p|^2=d_p^2$ almost everywhere.

For smooth $u$ with bounded gradient on $U$ set $E=D+\int_U|\nabla^2 u|^2\dd V$. If $E\le1$, then
\begin{align}
 \|\langle\nabla H_p,\nabla u\rangle-u+u(p)\|_{L^2(U)}\le C E^{1/(n+2)}.\label{p:mixed}
\end{align}
The gradient of the expression on the left is $(\nabla^2H_p-g)(\nabla u,\cdot)+\nabla^2u(\nabla H_p,\cdot)$. Its $L^2$ norm is at most $C\sqrt E$. Thus the expression differs from its mean by at most $C\sqrt E$ in $L^2$ by \eqref{pre:poin} on the same ball. On $B_p(t)\subset U$ its mean absolute value is at most $C(t+t^{-n/2}\sqrt D)$ by \eqref{vh:poisson}, $|\nabla f_p|\le t$ and the gradient bound on $u$. Its mean on $U$ is consequently bounded in absolute value by $C(t+t^{-n/2}\sqrt E)$. Take $t$ equal to a sufficiently small fixed multiple of $E^{1/(n+2)}$, or let $t\downarrow0$ if $E=0$.

If $p,q$ satisfy the same bounds on a common domain, $u=H_q-H_p$ is harmonic and $\int_U|\nabla^2u|^2\dd V\le CD$ by \eqref{vh:hess}. Subtracting \eqref{p:mixed} at $p$ from the same estimate at $q$ and using \eqref{p:eik} at the two points gives, for small $D$,
\begin{align}
 \big\||\nabla(H_q-H_p)|^2-d(p,q)^2\big\|_{L^2(U)}\le C D^{1/(n+2)}.\label{p:distance}
\end{align}
Here $u(p)-u(q)$ differs from $d(p,q)^2$ by at most $CD^{1/(n+1)}$.

We will select functions by maximizing a Gram determinant. Suppose $0<\theta<1$ and a finite set of points of diameter at most eight is $\theta$-separated. Fix one of them, $p_0$. Give vector fields on $U$ the inner product obtained by averaging their pointwise inner products. If $D$ is sufficiently small in terms of $\theta$ and the preceding bounds, the vectors $\nabla(H_p-H_{p_0})$ have norms at most nine and mutual distances at least $\theta/2$ by \eqref{p:distance}. For $1\le k\le n$, if there are more than $(1+72/\theta)^{k-1}$ points, one can choose $p_1,\ldots,p_k$ with
\begin{align}
 \left(\fint_U\langle\nabla(H_{p_i}-H_{p_0}),\nabla(H_{p_j}-H_{p_0})\rangle\dd V\right)_{i,j=1}^k\ge\frac{\theta^2}{64k}I.\label{p:matrix}
\end{align}
Indeed, for every subspace of dimension at most $k-1$, some vector is at distance at least $\theta/8$ from it. Otherwise the projections are $\theta/4$-separated in a ball of radius nine, contrary to the bound obtained from disjoint balls of radius $\theta/8$. Thus the span has dimension at least $k$. Choose $k$ vectors maximizing the Gram determinant. This determinant equals the Gram determinant of any $k-1$ of them times the squared distance of the remaining vector to their span. Each such distance is therefore at least $\theta/8$. In a unit linear combination project off all but a term whose coefficient has absolute value at least $1/\sqrt k$. This proves \eqref{p:matrix}, also for $k=1$.

We specify the larger balls used below. Suppose $B\ge100$, $\Ric\ge0$ on $B_x(2000B)$ and $\Vol B_x(1)\ge v_0>0$. For $d(x,p)\le B$ put
\begin{align}
 D_p=\Theta_p(1)-\Theta_p(1000B).\nonumber
\end{align}
Take $\Omega=B_x(40B)$. Integration of \eqref{loc:volume} over $[60B,80B]$ gives $\sigma_p(\Omega)\le C(n,B)D_p$. If $D_p$ is sufficiently small in terms of $n,B,v_0$, a point at distance $100B$ from $x$ exists. Otherwise
\begin{align}
 D_p\ge(1-2^{-n})\Theta_p(200B)\ge(1-2^{-n})v_0/(\omega_n(200B)^n).\nonumber
\end{align}
Thus \eqref{vh:poisson} and \eqref{vh:hess} apply with right sides $CD_p$ and interior radius $30B$. We may use the estimates above on any fixed smaller ball containing the relevant points with a positive margin, in particular on $B_x(2B)$, or on $B_x(B/2)$ for points in $B_x(4)$.

\subsection{A volume criterion in codimension one}
\begin{lemma}\label{p:parity}
In the preceding setting fix $B,v_0$, a gradient bound $L$ and $\varepsilon>0$. There is $\eta=\eta(n,B,v_0,L,\varepsilon)>0$ such that if $u=(u_1,\ldots,u_{n-1})$ is smooth on $B_x(10)$ with $|du|\le L$ and
\begin{align}
 D_x+\int_{B_x(10)}\left(|\nabla^2u|^2+\sum_{a,b}|\langle\nabla u_a,\nabla u_b\rangle-\delta_{ab}|^2\right)\dd V\le\eta,\nonumber
\end{align}
then $\Theta_x(1)\ge1-\varepsilon$.
\end{lemma}

\begin{proof}
Let the left side tend to zero with the indicated bounds fixed. Translate $u$ to vanish at $x$, and put $t=2H_x-|u|^2$. On $B_x(4)$ we have
\begin{align}
 |\nabla t|^2-4t\to0,\qquad \langle\nabla t,\nabla u_a\rangle\to0,\qquad \nabla^2 t-2\left(g-\sum_a du_a\otimes du_a\right)\to0\label{p:t}
\end{align}
in $L^2$. These follow by differentiation, \eqref{p:mixed}, \eqref{p:eik} and \eqref{vh:hess}. The first relation and the Lipschitz bound imply that the negative part of $t$ tends uniformly to zero on $B_x(3)$, by the lower volume bound for fixed small balls. Taking the trace of the third relation gives $\Delta t\to2$ in $L^2$. For a cutoff $\zeta$ from \eqref{pre:cut} supported on $B_x(1/2)$ and equal to one on $B_x(1/4)$,
\begin{align}
 0<c\le\int\zeta\Delta t\dd V=\int t\Delta\zeta\dd V\le C\int_{B_x(1/2)}|t|\dd V\nonumber
\end{align}
for all large indices. Boundedness of $t$ and the vanishing negative part give a fixed $a>0$ such that $\{t>4a^2\}\cap B_x(1/2)$ has volume at least $a$ after decreasing $a$.

On $\{t>0\}$ use $F=(u,\sqrt t)$. For every fixed $b>0$ on $\{t>b^2\}\cap B_x(2)$ its gradients are bounded, its Gram matrix $Q$ tends to $I$ in $L^2$ by \eqref{p:t}, and $\nabla^2 F\to0$ in $L^2$. Indeed
\begin{align}
 \sqrt t\,\nabla^2\sqrt t=\tfrac12\nabla^2 t-d\sqrt t\otimes d\sqrt t,\nonumber
\end{align}
and the norm of $g-\sum_{j=1}^n dF_j\otimes dF_j$ equals $|Q-I|$.

Fix $0<b<a$ and $3/4<r<1$. In the Euclidean domain $V=\{w:|w|<r,\ w_n>b\}$ count preimages of $F$ in $B_x(2)$. All preimages lie in $B_x(1)$ for large indices since $|F|^2=2H_x$ converges uniformly to $d_x^2$. Almost every $w$ has an even number $N(w)$ of preimages. Write $w'=(w_1,\ldots,w_{n-1})$. By Sard's theorem we may assume that $w'$ is regular for $u$ and $(w',w_n^2)$ is regular for $(u,t)$. The excluded parameters have measure zero since $w_n>b$. Thus $w_n^2$ is a regular value of $t$ on the level $u=w'$. The set $\{u=w',\ t\le w_n^2\}\cap B_x(2)$ is a compact one-dimensional manifold with boundary, since $2H_x\le |w|^2$ there. Its boundary consists of exactly the preimages counted. Every compact one-dimensional manifold has an even number of boundary points.

Take a smooth $0\le\chi(Q)\le1$ equal to one for $|Q-I|\le1/4$ and supported where $|Q-I|<1/2$. The function $N_\chi(w)=\sum_{F(z)=w}\chi(Q(z))$ is smooth in $V$. Locally it is a finite sum over inverse branches since the relevant support is compact over compact subsets and $|dF^{-1}|$ is bounded there. By change of variables,
\begin{align}
 \int_V |N-N_\chi|\dd w &\le C_b\int_{F^{-1}(V)} |Q-I|^2\dd V_g\longrightarrow0,\nonumber\\
 \int_V|\nabla N_\chi|\dd w &\le C_b\int_{F^{-1}(V)}|\nabla^2F|\dd V_g\longrightarrow0.\nonumber
\end{align}
Indeed the derivative of each summand is bounded by $C_b|\nabla^2F|$ on the branch, and the Jacobian is bounded. By the area formula,
\begin{align}
 \left|\int_V N\dd w-\Vol F^{-1}(V)\right|&\le\int_{F^{-1}(V)}|\sqrt{\det Q}-1|\dd V_g\nonumber\\
 &\le C_b\int_{F^{-1}(V)}|Q-I|\dd V_g\longrightarrow0.\nonumber
\end{align}
By the Euclidean $L^1$ Poincar\'e inequality on $V$ applied to $N_\chi$, the $L^1$ distance of $N$ from its own mean tends to zero. This mean is bounded below by a positive constant since $F^{-1}(V)$ contains the subset of $B_x(1/2)$ with $t>4a^2$. Thus the measure of $\{N=0\}$ tends to zero. Elsewhere $N\ge2$ almost everywhere by parity. As $F^{-1}(V)\subset B_x(1)$, we conclude that
\begin{align}
 \varliminf_{i\to\infty}\Vol B_x(1)\ge 2|V|.\nonumber
\end{align}
Let $b\downarrow0$, $r\uparrow1$ and apply Bishop comparison. Thus $\Theta_x(1)\to1$, proving the asserted threshold by contradiction.
\end{proof}

\section{Harmonic functions on a ball}\label{hp:sect}

\subsection{An intrinsic variational problem}
For a harmonic tuple $u=(u_1,\ldots,u_k)$ write $Q_{ij}=\langle\nabla u_i,\nabla u_j\rangle$, with average $Q_B$ on a ball $B$. We use the measure
\begin{align}
 d\mathcal A(u)=\sum_i\big(|\nabla^2u_i|^2+\Ric(\nabla u_i,\nabla u_i)\big)\dd V=\tfrac12\Delta\operatorname{tr}Q\dd V.\nonumber
\end{align}
On $B=B_x(t)$ with $\Ric\ge0$ on $2B$ put
\begin{align}
 E(B)=\inf\big\{\mathcal A(u)(B): u:B\to\mathbb R^n\ \text{harmonic},\ u(x)=0,\ Q_B=I\big\}.\label{hp:energy}
\end{align}
The infimum is $+\infty$ for an empty class. When lengths and the functions are multiplied by $a>0$, the constraint is unchanged and the energy is multiplied by $a^{n-2}$.

For any harmonic tuple with $k\le n+1$ and $Q_B=I$, and $0<b<1$, we have
\begin{align}
 \sup_{B_x(bt)}|du|^2&\le C(n,b),\nonumber\\
 \int_{B_x(bt)}|Q-I|^2\dd V&\le C(n,b)t^2\int_B|\nabla^2u|^2\dd V.\label{hp:normalized}
\end{align}
Indeed $|\nabla(\xi\cdot u)|^2$ is subharmonic with mean one for every unit $\xi$. Apply \eqref{pre:mean} on balls of radius $(1-b)t/4$ and use the volume comparison in the proof of \eqref{pre:sob}. For $v=|\nabla(\xi\cdot u)|$, the same-ball inequality \eqref{pre:poin} gives
\begin{align}
 \int_B(v-1)^2\dd V=2(1-v_B)\Vol B\le2\int_B(v-v_B)^2\dd V\le Ct^2\int_B|\nabla^2u|^2\dd V.\nonumber
\end{align}
Use the interior bound for $v+1$ and polarize to get \eqref{hp:normalized}.

The minimum in \eqref{hp:energy} is attained when finite. By \eqref{hp:normalized} and the central values, a minimizing sequence is locally bounded. Interior harmonic estimates give a subsequence converging smoothly on compact subsets. To pass the constraint to the limit, for $0<s<1/4$ observe that
\begin{align}
 \int_{B\setminus B_x((1-s)t)}|\nabla u|^2\dd V\le C(n)s\int_B\big(|\nabla u|^2+t^2|\nabla^2u|^2\big)\dd V.\nonumber
\end{align}
Along each minimizing ray compare $\nabla u$ by parallel translation at radius $r>(1-s)t$ to its value at $l\in[t/2,3t/4]$. Its squared norm is at most $2|\nabla u(l)|^2+2t\int_l^r|\nabla^2u|^2\dd a$. Average in $l$ and integrate in $r$ up to the smaller of $t$ and the cut time, using $J_x(r,\theta)\le2^{n-1}J_x(a,\theta)$ for $t/2\le a\le r$. This proves the claim. Thus the limit is admissible, and lower semicontinuity on exhaustion gives the minimum.

If $t^2 E(B)/\Vol B$ is sufficiently small in terms of $n$, the minimizing tuple is unique up to an orthogonal transformation. Use the inner product $\fint_B\langle\nabla v,\nabla w\rangle\dd V$ on harmonic functions vanishing at $x$ with finite Dirichlet integral and finite energy. Polarize the scalar energy $\mathcal A(v)(B)$ to a bilinear form. Diagonalize this form within a minimizing span. Rotating any one entry toward a unit function perpendicular to the whole span preserves admissibility, so the cross term vanishes by differentiation. Thus each diagonalized entry satisfies the eigenvalue identity against every test in this space, with eigenvalue at most $E(B)$. Explicitly, for such an entry $v$ and any test $w$,
\begin{align}
 \int_B\left(\langle\nabla^2v,\nabla^2w\rangle+\Ric(\nabla v,\nabla w)\right)\dd V=\mathcal A(v)(B)\fint_B\langle\nabla v,\nabla w\rangle\dd V.\nonumber
\end{align}
If another minimizing span differed, take one of its diagonalized entries outside the first span. Its orthogonal projection onto the complement of the first span satisfies the same eigenvalue identity since the cross terms vanish. Normalizing and adjoining it gives $n+1$ functions with $Q_B=I$ and total energy at most $2E(B)$. But $|Q-I|\ge1$ pointwise by rank, contradicting \eqref{hp:normalized} with $b=1/2$ and comparison.

\subsection{Harmonic coordinates}

Successive linear changes of harmonic functions occur in the transformation arguments of Cheeger and Naber \cite{CN}, Cheeger, Jiang and Naber \cite[Proposition 7.7]{CJN} and Huang and Huang \cite{HH}. We give the full-dimensional argument using the mixed inner products with a minimizing tuple.

\begin{theorem}\label{hp:thm}
Fix $0<\tau<10^{-3}$. There exist $0<\delta,\gamma<\tau$ depending only on $n,\tau$ with the following property. Suppose
\begin{align}
 \Ric\ge0\quad\text{on }B_o(2),\qquad \Vol B_o(1)\ge(1-\delta)\omega_n.\nonumber
\end{align}
There is a harmonic $u:B_o(1/4)\to\mathbb R^n$ with $u(o)=0$, $|du|\le2$ and
\begin{align}
 \frac{1}{\Vol B_o(1/4)}\int_{B_o(1/4)} |Q-I|^2\dd V\le\gamma^2.\label{hp:avg}
\end{align}
Every harmonic $u$ with $u(o)=0$ and \eqref{hp:avg} restricts to a diffeomorphism on $B_o(1/8)$, with $|du|\le2$ there. Its image contains $B_{\mathbb R^n}(0,1/16)$, and for $x,y\in\overline B_o(1/8)$ we have
\begin{align}
 |u(x)-u(y)|&\ge c(n)d(x,y)^{1+1/(2(n-1))},\label{hp:inv}\\
 \big||u(x)-u(y)|-d(x,y)\big|&\le\tau.\nonumber
\end{align}
\end{theorem}

\begin{proof}
Write $\delta_o=1-\Theta_o(1)$. All constants through the scale improvement depend only on $n$ unless otherwise indicated.

\smallskip
\noindent\textit{Construction on one ball.}
We first construct a harmonic tuple $y$ on $B_o(1/4)$, centered at $o$, with $|dy|\le2$ and
\begin{align}
 \int_{B_o(1/4)}\left(|Q_y-I|^2+\sum_a\big(|\nabla^2 y_a|^2+\Ric(\nabla y_a,\nabla y_a)\big)\right)\dd V\le C(n)\delta_o,\label{hp:linear}
\end{align}
where $Q_y$ is its Gram matrix. For each $p\in\overline B_o(1/32)$ take the replacement $H_p$ on $B_o(1/3)$. The mass of $\sigma_p$ there is bounded by $C\delta_o$ by \eqref{vol:inside} and \eqref{loc:volume} on $[3/8,2/5]$. A point at distance $1/2$ from $o$ exists for small $\delta_o$ by comparison. Apply Section~\ref{pre:poisson} with $a=5/16$ and exterior distance $1/2$.

Take a maximal $\theta$-separated subset of $\overline B_o(1/32)$ containing $o$. It has at least $(1-\delta_o)(32\theta)^{-n}$ points by covering and comparison. Fix $\theta$ so small that this exceeds $(1+72/\theta)^{n-1}$ for $\delta_o\le1/2$. Use \eqref{p:matrix} with $p_0=o$, $k=n$ and $U=B_o(9/32)$. Normalizing the selected differences by the inverse square root of their mean Gram matrix costs a bounded factor. After subtracting the central values, \eqref{vh:hess} gives $E(U)\le C\delta_o$. Choose a minimizing tuple $y$ on $U$. Equation \eqref{hp:normalized} on $B_o(17/64)$ gives $\int_{B_o(17/64)}|Q_y-I|^2\dd V\le C\delta_o$. For each unit $c\in\mathbb R^n$, $(|\nabla(c\cdot y)|^2-1)_+$ is subharmonic and bounded by $|Q_y-I|$. Applying \eqref{pre:mean} on balls of fixed small radius gives $|dy|\le2$ on $B_o(1/4)$. This proves \eqref{hp:linear}, and hence existence in \eqref{hp:avg} for any prescribed $\gamma$ if $\delta$ is small enough.

\smallskip
\noindent\textit{Oscillation on a smaller ball.}
Let $u$ now be any harmonic $n$-tuple on $B_o(1)$ with
\begin{align}
 \fint_{B_o(1)}|Q-I|\dd V\le e\le1,\qquad \sqrt{\delta_o}\le e.\nonumber
\end{align}
For $e$ sufficiently small, \eqref{hp:linear} gives a reference tuple $y$. We claim that for $0<\theta<1/32$,
\begin{align}
 \fint_{B_o(\theta)}|Q-Q_{B_o(\theta)}|\dd V&\le C\theta e+C\theta^{-n}\sqrt{\delta_o},\label{hp:decay}\\
 |Q_{B_o(\theta)}-I|&\le Ce+C\theta^{-n}\sqrt{\delta_o}.\nonumber
\end{align}
The mean value inequality gives $|du|\le C$ on $B_o(1/2)$. Integrate $\tfrac12\Delta\operatorname{tr}(Q-I)$ against a cutoff from \eqref{pre:cut} supported in this half ball and equal to one on $B_o(1/4)$. Bochner gives
\begin{align}
 \int_{B_o(1/4)}\sum_i\big(|\nabla^2u_i|^2+\Ric(\nabla u_i,\nabla u_i)\big)\dd V\le Ce.\nonumber
\end{align}
Put $A_{ia}=\langle\nabla u_i,\nabla y_a\rangle$. On $\Omega=B_o(1/6)$ let $H$ be the harmonic matrix with $H-A\in H^1_0(\Omega)$ entrywise. The identity
\begin{align}
 \tfrac12\Delta A_{ia}=\langle\nabla^2u_i,\nabla^2y_a\rangle+\Ric(\nabla u_i,\nabla y_a)\nonumber
\end{align}
and \eqref{hp:linear} give $\int_\Omega|\Delta A|\dd V\le C\sqrt{e\delta_o}$ by Cauchy--Schwarz. The maximum principle bounds $|H|+|A|$ by $C$. If $w$ solves $-\Delta w=1$ with zero boundary values, $0\le w\le C$ by the barrier in Section~\ref{pre:poisson}. For each entry $v$ of $H-A$, test this equation with $\sqrt{v^2+\varepsilon^2}-\varepsilon$ and the equation for $v$ with $wv/\sqrt{v^2+\varepsilon^2}$. Both tests belong to $H^1_0(\Omega)$ by the chain rule and boundedness. The term involving $w\varepsilon^2|\nabla v|^2/(v^2+\varepsilon^2)^{3/2}$ is nonnegative. Letting $\varepsilon\downarrow0$ gives $\int_\Omega |v|\dd V\le C\int_\Omega|\Delta v|\dd V$. Consequently
\begin{align}
 \int_\Omega|HH^t-Q|\dd V&\le C\int_\Omega\big(|H-A|+|Q_y-I|\big)\dd V\le C\sqrt{\delta_o}.\label{hp:product}
\end{align}
Indeed $AA^t-Q=du((dy)^*dy-I)(du)^*$ and $|(dy)^*dy-I|=|Q_y-I|$.

It follows that $\int_\Omega|HH^t-I|\dd V\le Ce$. A cutoff test of $\Delta\operatorname{tr}(HH^t-I)=2|\nabla H|^2$ gives $\int_{B_o(1/8)}|\nabla H|^2\dd V\le Ce$. By \eqref{pre:mean} on the subharmonic squared gradients,
\begin{align}
 \sup_{B_o(1/16)}\big(|\nabla H|+|H-H(o)|\big)\le C\sqrt e.\nonumber
\end{align}
For the product, use the harmonic matrix
\begin{align}
 L=HH^t-I-(H-H(o))(H-H(o))^t.\nonumber
\end{align}
Its entries are affine in those of $H$ and $\int_{B_o(1/16)}|L|\dd V\le Ce$. The mean value inequality applied to absolute values gives $\sup_{B_o(3/64)}|L|\le Ce$. Testing each entry against itself times a squared cutoff gives $\int_{B_o(5/128)}|\nabla L|^2\dd V\le Ce^2$. Thus $\sup_{B_o(1/32)}|\nabla L|\le Ce$ by \eqref{pre:mean}. Adding back the quadratic term proves
\begin{align}
 \sup_{B_o(1/32)}\big(|HH^t-I|+|\nabla(HH^t)|\big)\le Ce.\nonumber
\end{align}
Compare $HH^t$ with its value at $o$ along radial segments and use \eqref{hp:product} and the volume lower bound. This gives \eqref{hp:decay}.

\smallskip
\noindent\textit{Estimates for pairs of points.}
Let $u$ be harmonic on $B_o(1)$. For this estimate suppose only that $\Theta_o(1)\ge1/2$, $\Ric\ge0$ on the double ball and $\fint_{B_o(1)}|Q-I|\dd V\le e\le1$. For each $\varepsilon>0$ and sufficiently small $e=e(n,\varepsilon)$,
\begin{align}
 |du|&\le2\quad\text{on } B_o(3/4),\nonumber\\
 \big||u(x)-u(z)|-d(x,z)\big|&\le\varepsilon\qquad (x,z\in\overline B_o(1/2)).\label{hp:pair}
\end{align}
The gradient bound follows as for $y$ above by testing all unit combinations. Fix $0<\eta<1/16$. On $B_o(1-2\eta)$ the cutoff test of $\Delta\operatorname{tr}(Q-I)$ gives $\int|\nabla^2u|^2\dd V\le C(n,\eta)e$. For almost every pair $x,z\in B_o(1/2-\eta)$, let $\ell=d(x,z)$. Along their unit speed minimizing segment with initial velocity $V$,
\begin{align}
 \big||u(x)-u(z)|-\ell\big|&\le\ell |Q(x)-I|+\ell\int_{[x,z]}|\nabla^2u|\dd s.\nonumber
\end{align}
Indeed $||du_x(V)|-1|\le |(du_x)^*du_x-I|=|Q(x)-I|$ and the derivative of the velocity of the image curve is its directional Hessian. The integral of this bound over the pairs is at most $C(n,\eta)\sqrt e$ by \eqref{pre:segment}. Given any two points of $\overline B_o(1/2)$, move each toward $o$ by $2\eta$, stopping at $o$ if necessary. The $\eta/2$-balls about the resulting points lie in $B_o(1/2-\eta)$ and have volumes bounded below in terms of $n,\eta$. Averaging supplies a pair in their product with error at most $C(n,\eta)\sqrt e$. Returning to the given points costs at most $15\eta$ by the gradient bound along the short segments. Choose $\eta$ and then $e$ to prove \eqref{hp:pair}.

\smallskip
\noindent\textit{Normalization on smaller balls.}
Return to the map $u$ in \eqref{hp:avg}. Applying \eqref{hp:pair} in units $1/4$ gives the gradient and distance estimates of the theorem if $\gamma$ is small enough. For $B=B_x(r)$ with $Q_B>0$, use $Q_B^{-1/2}(u-u(x))/r$ in the metric $r^{-2}g$. Its Gram matrix is $Q_B^{-1/2}Q Q_B^{-1/2}$. Given $\beta>0$, for sufficiently small $\delta,\gamma$, every $x\in B_o(3/16)$ and $0<r\le1/16$ satisfy
\begin{align}
 Q_B>0,\qquad \fint_B |Q_B^{-1/2}Q Q_B^{-1/2}-I|\dd V\le\beta.\label{hp:all}
\end{align}
To see this, choose $\theta<1/32$ so that the first coefficient $C\theta$ in \eqref{hp:decay} is at most $1/4$. Choose $e>0$ sufficiently small with $4\theta^{-n}e\le\beta$. By \eqref{vol:inside} the volume deficits $1-\Theta_x(r)$ at all the stated centers and radii are at most $C(n)\delta$. Take $\delta$ so small that the second term in \eqref{hp:decay} is at most $e/4$ at every such scale and $\sqrt{1-\Theta_x(r)}\le e$. In particular a normalized tuple of mean absolute error at most $e$ has mean Gram matrix between $I/2$ and $2I$ on the concentric $\theta$-ball, with mean oscillation at most $e/2$. Normalizing there costs a factor at most two. Successive normalizations agree with direct normalization up to an orthogonal matrix, since two invertible matrices taking the same positive form to $I$ differ by a left orthogonal factor.

At $r=1/16$ the normalized error is at most $e$ for small $\gamma$, by \eqref{hp:avg}, inclusion and comparison. Iterate at $r=\theta^j/16$. At intermediate radii the preceding normalized error has mean at most $\theta^{-n}e$ by comparison. The mean matrix thus differs from $I$ by at most $\theta^{-n}e$. Subtracting this mean and normalizing costs at most $4\theta^{-n}e$ in total, proving \eqref{hp:all}.

Take $\beta$ small enough for \eqref{hp:pair} with $\varepsilon=1/8$ on each normalized ball and for $1-2^n\beta\ge 2^{-1/(n-1)}$. Fix $x\in\overline B_o(1/8)$. For $0<s/2\le r\le s\le1/16$, averaging the normalized error in \eqref{hp:all} on $B_x(r)$ costs a factor at most $2^n$ by comparison. Thus
\begin{align}
 Q_{B_x(r)}\ge (1-2^n\beta)Q_{B_x(s)}.\nonumber
\end{align}
At $s=1/16$ we have $Q_{B_x(s)}\ge I/2$ by \eqref{hp:avg} for small $\gamma$. Iterating at dyadic radii and taking one final step to $r$ with $2^{-j-1}/16<r\le2^{-j}/16$, $j\ge0$, gives
\begin{align}
 Q_{B_x(r)}\ge\tfrac12\,2^{-(j+1)/(n-1)}I\ge c(n)r^{1/(n-1)}I.\nonumber
\end{align}
For $z\in\overline B_o(1/8)$ with $0<d(x,z)\le1/64$, put $r=4d(x,z)$. By \eqref{hp:pair} applied to the normalized tuple,
\begin{align}
 \big|Q_{B_x(r)}^{-1/2}(u(z)-u(x))\big|\ge r(1/4-1/8)=r/8.\nonumber
\end{align}
Combining the last two inequalities proves \eqref{hp:inv} at these distances. At greater distances the additive estimate gives $|u(z)-u(x)|\ge d(x,z)/2$ since $\tau<10^{-3}$.

Thus $u$ is injective on $B_o(1/8)$. If $du_x$ had a unit kernel vector there, Taylor's theorem along the unit speed geodesic starting in that direction would give $|u(z)-u(x)|\le C_x d(x,z)^2$ for its nearby points $z$, contradicting \eqref{hp:inv} since $1+1/(2(n-1))<2$. The inverse function theorem gives a diffeomorphism onto the image. By compactness and openness, each boundary point of the image comes from the domain sphere, hence has norm at least $1/8-\tau$. Since $u(o)=0$, the image contains $B_{\mathbb R^n}(0,1/16)$.

First fix $\beta$ as above and then $\theta,e$ for the iteration. Choose $\gamma$ for the initial normalization and the prescribed $\tau$. Finally decrease $\delta$ for the iteration and for existence with this $\gamma$.
\end{proof}

\subsection{Approximation of one-forms}\label{forms}
Under the volume and curvature hypotheses of Theorem~\ref{hp:thm}, take $\delta$ sufficiently small for $\tau=10^{-5}$. Let $y$ be the resulting chart. Use its inverse on $B_o(1/8)$ to set
\begin{align}
 \mathcal O=y^{-1}(B_{\mathbb R^n}(0,1/32)).\nonumber
\end{align}
This smooth relatively compact domain contains $B_o(1/100)$ and lies in $B_o(1/8)$. For every smooth one-form $\beta$ on a neighborhood of its closure there is a smooth function $f$ on $\overline{\mathcal O}$ with
\begin{align}
 \|\beta-df\|_{L^2(\mathcal O,g)}\le C(n)\|d\beta\|_{L^2(\mathcal O,g)}.\label{vh:primitive}
\end{align}
Regard $\beta$ first as a one-form on the Euclidean coordinate ball. Average its line integrals from $z$ to the variable point $w$ over $z$ with a fixed smooth probability density supported in the concentric half ball. This gives $f$. Differentiating
$\int_0^1\beta_{z+t(w-z)}(w-z)\dd t$
and integrating by parts leaves the value of $\beta$ at $w$ and an error bounded by the average of
$\int_0^1t|w-z||d\beta|_{\rm Eucl}(z+t(w-z))\dd t$.
Changing variables to $b=z+t(w-z)$ gives $1-t\ge c|w-b|$ and Jacobian factor $(1-t)^{-n}$. Hence
\begin{align}
 |\beta-df|_{\rm Eucl}(w)\le C\int |w-b|^{1-n}|d\beta|_{\rm Eucl}(b)\dd b.\nonumber
\end{align}
Set $w=y(x)$ and change variables $b=y(z)$. If $J_y$ denotes the absolute Jacobian of $y$, then
\begin{align}
 J_y(z)|d\beta|_{\rm Eucl}(y(z))\le |dy_z|^{n-2}|d\beta|_g(z).\nonumber
\end{align}
Indeed in singular bases each coefficient of the two-form is divided by two singular values, and multiplication by $J_y$ leaves the product of the other $n-2$. Since $|dy|\le2$, pulling back the one-form on the left of the preceding integral estimate and using \eqref{hp:inv} gives
\begin{align}
 |\beta-df|_g(x)&\le C\int_{\mathcal O}|y(x)-y(z)|^{1-n}|d\beta|_g(z)\dd V_z\nonumber\\
 &\le C\int_{\mathcal O}d(x,z)^{1/2-n}|d\beta|_g(z)\dd V_z.\nonumber
\end{align}
For fixed $x\in\mathcal O$ the integral of the kernel on $2^{-j-1}<d(x,z)\le 2^{-j}$ is at most $C2^{-j/2}$ by volume comparison. Summing over $j\ge0$ bounds its integral on $\mathcal O$ uniformly, and the same holds with $x,z$ interchanged. Cauchy--Schwarz with this kernel as weight gives
\begin{align}
 |\beta-df|_g^2(x)\le C\int_{\mathcal O}d(x,z)^{1/2-n}|d\beta|_g^2(z)\dd V_z.\nonumber
\end{align}
Integration in $x$ and Tonelli's theorem prove \eqref{vh:primitive}.

Let $\alpha$ be such a one-form and let $u$ be harmonic in $\mathcal O$ with boundary data given by the function $f$ for $\beta=\alpha$. On $B_o(b)$ with $b=1/400$ we have
\begin{align}
 &\int_{\mathcal O}|du-\alpha|^2\dd V+\int_{B_o(b)}\big(|\nabla^2u|^2+\Ric((du-\alpha)^\sharp,(du-\alpha)^\sharp)\big)\dd V\nonumber\\
 &\hspace{30mm}\le C(n)\int_{\mathcal O}|\nabla\alpha|^2\dd V.\label{vh:approx}
\end{align}
Indeed for $w=u-f$ we have
\begin{align}
 \int_{\mathcal O}|dw|^2\dd V=\int_{\mathcal O}\big(\langle\alpha-df,dw\rangle+w\operatorname{div}\alpha^\sharp\big)\dd V.\nonumber
\end{align}
Extend $w$ by zero and apply \eqref{pre:poin} on $B_o(1/4)$, where $w$ vanishes on a definite volume fraction by comparison and the volume hypothesis. This bounds $\|w\|_2$ by $C(n)\|dw\|_2$. Now \eqref{vh:primitive} and Cauchy--Schwarz give the first estimate in \eqref{vh:approx}.

For any compactly supported smooth one-form $\eta$ in $\mathcal O$, we have
\begin{align}
 \int\big(|\nabla\eta|^2+\Ric(\eta^\sharp,\eta^\sharp)\big)\dd V=\int\big(|d\eta|^2+|\operatorname{div}\eta^\sharp|^2\big)\dd V.\label{vh:hodge}
\end{align}
Here $|d\eta|^2=|\nabla\eta|^2-\sum_{i,j}\nabla_i\eta_j\nabla_j\eta_i$ in an orthonormal frame, using the exterior form norm. Integrating the mixed term by parts and using $\nabla_i\nabla_j\eta^i=\nabla_j\nabla_i\eta^i+\Ric_{jk}\eta^k$ gives \eqref{vh:hodge}. Take $\eta=\zeta(du-\alpha)$ with $\zeta$ supported in $B_o(1/100)$, equal to one on $B_o(b)$, and $|\nabla\zeta|\le C(n)$. Since $du$ is closed and coclosed, the right side is bounded by $C(n)\int_{\mathcal O}(|\nabla\alpha|^2+|du-\alpha|^2)\dd V$. This proves \eqref{vh:approx} by nonnegativity of Ricci curvature. We will also use the bound
\begin{align}
 \sup_{B_o(b)}|du|^2\le C(n)\int_{\mathcal O}(|\alpha|^2+|\nabla\alpha|^2)\dd V,\nonumber
\end{align}
which follows by \eqref{pre:mean} on $B_o(2b)$ and the first estimate.

\section{A weighted scalar curvature estimate}\label{gn:section}

Let $n\ge3$, $m=n-2$, and let $u=(u_1,\ldots,u_n)$ be a smooth harmonic coordinate diffeomorphism on an open set in a smooth $n$-manifold. Assume that its image contains $[-3,3]^n$, that $\Ric\ge0$ on the inverse image of this cube and that $|\nabla u_i|\le L$ there, with $L\ge1$. Define
\begin{align}
 U_b&=u^{-1}((-b,b)^n),\qquad Q_{ij}=\langle\nabla u_i,\nabla u_j\rangle,\qquad |\nabla^2u|^2=\sum_{i=1}^n |\nabla^2u_i|^2,\nonumber\\
 E&=\int_{U_3}\left(|Q-I|^2+|\nabla^2u|^2+\sum_{i=1}^n\Ric(\nabla u_i,\nabla u_i)\right)\dd V.\nonumber
\end{align}
In this section $E$ denotes the displayed integral on the coordinate box and $C$ depends only on $n,L$.

Consider the two-dimensional levels $\Sigma$ of $(u_1,\ldots,u_m)$ with normal bundle $N$. Write $s_1\ge\cdots\ge s_m>0$ for the singular values of the differential of $(u_1,\ldots,u_m)$ and
\begin{align}
 q=|du_1\wedge\cdots\wedge du_m|=\prod_{a=1}^m s_a.\nonumber
\end{align}

\begin{proposition}\label{gs:prop}
Under the assumptions above,
\begin{align}
 \int_{U_{1/2}} Rq\dd V\le C(n,L) E.\label{gs:weighted}
\end{align}
\end{proposition}

\noindent\textit{Proof of Proposition~\ref{gs:prop}.} For an orthonormal basis $e_1,\ldots,e_m$ of $N$, put
\begin{align}
 K_N=\sum_{1\le a<b\le m}K(e_a,e_b),\qquad \operatorname{tr}_N\Ric=\sum_{a=1}^m\Ric(e_a,e_a),\nonumber
\end{align}
where $K(e_a,e_b)$ is the ambient sectional curvature. Both traces are independent of the basis. Let $A$ be the second fundamental form of $\Sigma$, $A^a=\langle A,e_a\rangle$ and $K$ its Gaussian curvature. Decomposing the ambient scalar curvature into normal, mixed and tangential planes and then using the Gauss equation gives
\begin{align}
 qK=\tfrac12 qR-q\operatorname{tr}_N\Ric+qK_N+q\sum_{a=1}^m\det A^a.\label{gn:gauss}
\end{align}

\subsection*{A Bochner estimate for the Jacobian}
We first prove
\begin{align}
 \int_{U_{5/2}}q\left(\operatorname{tr}_N\Ric+|A|^2\right)\dd V\le C E.\label{gn:bochner}
\end{align}
At the point of calculation, apply a constant orthogonal transformation to the first $m$ functions to arrange $\nabla u_a=s_a e_a$, $1\le a\le m$. Complete the basis by tangent vectors $e_{m+1},e_{m+2}$. We use $a,b$ from $1$ to $m$, $\alpha$ from $m+1$ to $n$ and $j,k$ from $1$ to $n$. At this point write $h_{ajk}=\nabla^2u_a(e_j,e_k)/s_a$, with the constants $s_a$ used for normalization only at this point. For the Gram matrix $B$ of the functions $u_a/s_a$ one has $B=I$, $\nabla_k B_{ab}=h_{abk}+h_{bak}$ and $\Delta B_{aa}/2=\sum_{j,k}h_{ajk}^2+\Ric(e_a,e_a)$ by Bochner's formula. Since $\sqrt{\det B}$ differs from $q$ by a constant factor, differentiating twice gives
\begin{align}
 \frac{\Delta q}{q}&=\tfrac12\operatorname{tr}\Delta B-\tfrac12\sum_k\operatorname{tr}\big((\nabla_k B)^2\big)+\tfrac14\sum_k(\operatorname{tr}\nabla_k B)^2\nonumber\\
 &=\operatorname{tr}_N\Ric+\sum_{a,\alpha,k}h_{a\alpha k}^2+\sum_{a\ne b,k}\big(h_{aak}h_{bbk}-h_{abk}h_{bak}\big).\label{gn:identity}
\end{align}
The terms with $a=b$ cancel exactly. For $a\ne b$, $q/(s_a s_b)$ is a product of the remaining singular values, bounded by $C$. Thus after multiplication by $q$ the last sum has absolute value at most $C|\nabla^2u|^2$. The identity $du_a|_{T\Sigma}=0$ also gives $A^a(e_\alpha,e_\beta)=-h_{a\alpha\beta}$ for tangent indices $\alpha,\beta$.

Take $0\le\psi\le1$ given by composing $u$ with a fixed smooth cutoff in $(-3,3)^n$ equal to one on $[-5/2,5/2]^n$. Harmonicity and the gradient bound give $|\Delta\psi|\le C$. By Taylor expansion at the identity, and boundedness when $|Q-I|\ge1/2$,
\begin{align}
 \left|q-1-\tfrac12\sum_{a=1}^m\big(|\nabla u_a|^2-1\big)\right|\le C|Q-I|^2.\nonumber
\end{align}
Consequently, by two integrations by parts and the scalar Bochner formula,
\begin{align}
 \int\psi\Delta q\dd V&\le \tfrac12\sum_{a=1}^m\int\psi\Delta|\nabla u_a|^2\dd V+C\int_{U_3}|Q-I|^2\dd V\le C E.\nonumber
\end{align}
Testing \eqref{gn:identity} proves \eqref{gn:bochner} by nonnegativity of $\Ric$.

\subsection*{A divergence formula for the normal sectional curvatures}
There is a smooth vector field $Z$ on the chart satisfying on $U_3$
\begin{align}
 |qK_N-\operatorname{div}Z|\le C|\nabla^2u|^2,\qquad |Z|\le C s_m|\nabla^2u|.\label{gn:flux}
\end{align}
For $m=1$ take $Z=0$. Otherwise let $D:\mathbb R^m\to TM$ have columns $\nabla u_a$, $1\le a\le m$. Write $S=(D^*D)^{1/2}$, $F=DS^{-1}$, so that $F$ is an isometry onto $N$. These are smooth even at repeated singular values. Indeed differentiation of $S^2=D^*D$ gives an invertible linear equation for the derivative of $S$, with divisors $s_a+s_b$ in a diagonal basis. The numerator in entry $ab$ is bounded by $(s_a+s_b)|\nabla D|$, so $|\nabla S|\le C|\nabla D|$.

For a fixed orthonormal basis of $\mathbb R^m$ let $e_a$ be its images by $F$. Define
\begin{align}
 \Omega_{ab}=\langle\nabla e_b,e_a\rangle,\qquad Z=q\sum_{a,b}\Omega_{ab}(e_b)e_a.\nonumber
\end{align}
The sum is unchanged by constant orthogonal changes of basis. At the point of calculation choose a constant basis diagonalizing $S$ there. Differentiating $D=FS$ and taking the skew part gives
\begin{align}
 F^*\nabla D-(\nabla D)^* F=\Omega S+S\Omega.\label{gn:polar}
\end{align}
In particular, since $\Omega_{aa}=0$ and $q=\det S$,
\begin{align}
 |\Omega_{ab}|\le\frac{2|\nabla D|}{s_a+s_b},\quad |\nabla e_a|\le\frac{C|\nabla D|}{s_a},\quad |\nabla q|\le\frac{Cq|\nabla D|}{s_m}.\nonumber
\end{align}
The middle bound follows from $s_a\nabla e_a=(\nabla D-F\nabla S)_a$. Thus $|Z|\le C s_m|\nabla D|$ since $q\le C s_{m-1}s_m$. When taking the divergence, all terms differentiating $q$ or either vector outside $\Omega$ are bounded by $Cq|\nabla D|^2/(s_m s_{m-1})$. The remaining term is
\begin{align}
 q\sum_{a,b}(\nabla_{e_a}\Omega_{ab})(e_b)=\tfrac q2\sum_{a,b}d\Omega_{ab}(e_a,e_b),\nonumber
\end{align}
by skew symmetry. With $\mathcal R(X,Y)=[\nabla_X,\nabla_Y]-\nabla_{[X,Y]}$,
\begin{align}
 d\Omega_{ab}(X,Y)&=\langle\mathcal R(X,Y)e_b,e_a\rangle+\langle\nabla_Y e_b,\nabla_X e_a\rangle-\langle\nabla_X e_b,\nabla_Y e_a\rangle.\nonumber
\end{align}
The curvature terms give $qK_N$. For $a\ne b$ the two products times $q$ are bounded by $Cq|\nabla D|^2/(s_a s_b)\le C|\nabla D|^2$, and the diagonal terms vanish. This proves \eqref{gn:flux}.

\subsection*{The tangential curvature form}
On each level $\Sigma$ of the first $m$ coordinates define $D:\mathbb R^2\to T\Sigma$ by its columns $\nabla_\Sigma u_{m+1},\nabla_\Sigma u_n$. The coordinate hypothesis gives an isomorphism. Write $D=FS$ with $S=(D^*D)^{1/2}$ and $F$ an isometry. Orient the surface by the columns $e,e'$ of $F$ and put $\alpha(X)=\langle\nabla_X e,e'\rangle$ for tangent $X$. Using the induced connection, differentiation gives
\begin{align}
 d_\Sigma\alpha(e,e')=\langle\mathcal R^\Sigma(e,e')e,e'\rangle=-K.\nonumber
\end{align}
The relevant estimate for this choice of frame is
\begin{align}
 (\operatorname{tr}S)|\alpha|\le C\big(|\nabla^2u|+|A|\big).\label{gs:frame}
\end{align}
Indeed with $\Omega=F^*\nabla^\Sigma_X F$ skew symmetric, \eqref{gn:polar} for the induced connection gives
\begin{align}
 F^*\nabla^\Sigma_X D-(\nabla^\Sigma_X D)^*F=\Omega S+S\Omega=(\operatorname{tr}S)\Omega.\nonumber
\end{align}
The last equality follows by diagonalizing the two by two matrix $S$, and $\Omega_{21}=\alpha(X)$. Restriction of the two ambient Hessians to the surface adds only the contractions of $A$ with the corresponding gradients. This proves \eqref{gs:frame}.

Take $\phi$ to be a smooth cutoff in the coordinates supported in $U_2$, equal to one on $U_{1/2}$, with $0\le\phi\le1$ and bounded first coordinate derivatives. Only the last two coordinates vary on the surface, so
\begin{align}
 |\nabla\phi|\le C,\qquad |\nabla_\Sigma\phi|\le C\operatorname{tr}S.\nonumber
\end{align}
Let $\chi$ be a smooth function of $Q$, equal to one on $|Q-I|\le1/4$ and zero on $|Q-I|\ge1/2$, with $0\le\chi\le1$. On $|Q-I|\le1/2$ we have $|A|\le C|\nabla^2u|$ by the formula after \eqref{gn:identity}. Also $|Dv|\ge|v|/\sqrt2$ since the length of $Dv$ is the minimum of the lengths of ambient gradient combinations with last two coefficients $v$. Thus there
\begin{align}
 |\alpha|+|\nabla\chi|\le C|\nabla^2u|,\qquad R\le2\sum_i\Ric(\nabla u_i,\nabla u_i).\nonumber
\end{align}
For the last bound use $\sum_i\nabla u_i\otimes\nabla u_i\ge g^{-1}/2$ and $\Ric\ge0$.

Stokes' theorem on each surface gives
\begin{align}
 \int_\Sigma\phi(1-\chi)K\dd A_\Sigma=\int_\Sigma\big((1-\chi)d_\Sigma\phi-\phi\,d_\Sigma\chi\big)\wedge\alpha.\nonumber
\end{align}
All tests have compact support on the coordinate slices. The factor $\operatorname{tr}S$ in the derivative of $\phi$ cancels the one in \eqref{gs:frame}. The term with $d_\Sigma\chi$ is bounded in norm by $C|\nabla^2u|^2$. Integrate over the first $m$ coordinates by coarea. With $P=U_2\cap\{|Q-I|>1/4\}$ this yields
\begin{align}
 \left|\int\phi(1-\chi)qK\dd V\right|&\le C E+C\int_P q\big(|\nabla^2u|+|A|\big)\dd V\le C E.\label{gs:signed}
\end{align}
Here $\Vol P\le16E$, $q\le L^m$, and we used Cauchy--Schwarz and \eqref{gn:bochner}.

Use \eqref{gn:flux} with the single smooth test $\phi(1-\chi)$. It gives
\begin{align}
 \left|\int\phi(1-\chi)qK_N\dd V\right| &\le CE+\int |Z|\big((1-\chi)|\nabla\phi|+\phi|\nabla\chi|\big)\dd V\nonumber\\
 &\le CE.\nonumber
\end{align}
Indeed $|Z|\le C|\nabla^2u|$, and the region where $1-\chi\ne0$ has volume at most $16E$. Use Cauchy--Schwarz on $P$ for the first term and $|\nabla\chi|\le C|\nabla^2u|$ for the second. When $m=1$ the normal curvature sum is empty. Equations \eqref{gn:gauss}, \eqref{gn:bochner} and \eqref{gs:signed}, together with $2\sum_a|\det A^a|\le |A|^2$, now imply
\begin{align}
 \int \phi(1-\chi)qR\dd V\le CE.\nonumber
\end{align}
The integral with weight $\phi\chi$ is bounded by $CE$ since $Q\ge I/2$ on its support. Adding and using $R\ge0$ proves \eqref{gs:weighted}. \hfill$\square$

For coordinates centered anywhere and boxes of radius $3r$ and $r/2$, the same conclusion holds with $r^{-2}|Q-I|^2$ in place of $|Q-I|^2$ in $E$. This follows by scaling the metric by $r^{-2}$ and dividing the centered coordinates by $r$.

\section{Completion of $n-1$ harmonic directions}\label{nm:section}

The next estimate completes a tuple of $n-1$ harmonic functions. A single function with Hessian close to the metric controls this direction through a contracted Bianchi identity tested in the completed coordinates.

\begin{theorem}\label{nm:thm}
Let $n\ge3$, $L\ge1$, $\Ric\ge0$ on $B_o(2)$ and $\Vol B_o(1)\ge (1-\delta)\omega_n$. Suppose $u_1,\ldots,u_{n-1}$ are harmonic on $B_o(1)$, $h$ is smooth there with $\Delta h=n$, and
\begin{align}
 &\fint_{B_o(1/2)}\langle\nabla u_a,\nabla u_b\rangle\dd V=\delta_{ab}\ (1\le a,b<n),\quad \fint_{B_o(1/2)}|\nabla h|^2\dd V\le L^2,\nonumber\\
 &\int_{B_o(1/2)}\sum_{a<n}(|\nabla^2u_a|^2+\Ric(\nabla u_a,\nabla u_a))\dd V\nonumber\\
 &\qquad+\int_{B_o(1/2)}\big(|\nabla^2 h-g|^2+\Ric(\nabla h,\nabla h)\big)\dd V\le D.\label{nm:data}
\end{align}
For $\delta,D$ sufficiently small in terms of $n$, after subtraction of their central values the first $n-1$ functions extend to harmonic coordinates $u=(u_1,\ldots,u_n)$ centered at $o$ on a neighborhood of $\overline{U_{3r}}$, where $U_b=u^{-1}((-b,b)^n)$ as above and $r>0$ depends only on $n$. We have $B_o(r/8)\subset U_{r/2}$, $|du|\le 2$ on $U_{3r}$, and
\begin{align}
 \int_{U_{3r}}\left(r^{-2}|Q-I|^2+|\nabla^2u|^2+\sum_{i=1}^n\Ric(\nabla u_i,\nabla u_i)\right)\dd V\le C(n,L)D.\label{nm:conclusion}
\end{align}
\end{theorem}

A constant invertible change of the first $n-1$ functions gives the mean normalization if their mean Gram matrix is sufficiently close to the identity.

\begin{proof}
Constants in the construction of the coordinates depend only on $n$. After the function $h$ enters the proof they may also depend on $L$. We write $Y_i=\nabla u_i$, including $i=n$ once it is constructed.

\smallskip\noindent\textit{Construction of the last function.}
The squared gradients are subharmonic by the Bochner identity, so $|Y_a|\le C(n)$ for $a<n$ and $|\nabla h|\le C(n)L$ on $B_o(3/8)$ by the mean value inequality. Equation \eqref{hp:normalized} on $B_o(1/2)$ gives the estimate
\begin{align}
 \int_{B_o(1/4)}\sum_{a,b<n}|\langle Y_a,Y_b\rangle-\delta_{ab}|^2\dd V\le C D.\label{nm:first}
\end{align}

Use the domain $\mathcal O$ of Section~\ref{forms}, oriented by its chart. Let
\begin{align}
 \alpha=*(du_1\wedge\cdots\wedge du_{n-1}),\nonumber
\end{align}
where $*$ is the Hodge star on this domain. Then $\alpha(Y_a)=0$ for $a<n$, $|\alpha|^2=\det(\langle Y_a,Y_b\rangle)_{a,b<n}$, and
\begin{align}
 |\alpha|\le C,\qquad \int_{\mathcal O}\left(|\nabla\alpha|^2+(|\alpha|^2-1)^2\right)\dd V\le CD.\nonumber
\end{align}
Indeed differentiating the wedge costs at most $C\sum_{a<n}|\nabla^2u_a|$, and the determinant is Lipschitz on the bounded matrix range. Apply \eqref{vh:approx} to obtain $u_n$ with $|\nabla u_n|\le C$ on $B_o(b)$, $b=1/400$. Thus
\begin{align}
 \int_{B_o(b)}\left(|Q-I|^2+|\nabla^2u|^2\right)\dd V\le CD.\label{nm:approx}
\end{align}
The Gram estimate follows from \eqref{nm:first}, orthogonality of $\alpha$ to $du_a$, and the preceding bounds. By Theorem~\ref{hp:thm}, used at a fixed smaller scale after subtracting central values, these functions are harmonic coordinates on $B_o(b')$ for some fixed $0<b'<b/4$, $|du|\le2$ there, and their image contains a fixed Euclidean ball. In what follows take $r=r(n)>0$ small enough that $\overline{U_{6r}}\subset B_o(b')$. The upper differential bound then implies $B_o(r/8)\subset U_{r/2}$, decreasing $r$ if needed.

\smallskip\noindent\textit{The radial weight.}
Define $c_i$ to be the mean of $\langle Y_i,\nabla h\rangle-u_i$ on $B_o(b/2)$. These constants are bounded by $C(n,L)$. The gradients of the averaged functions have norm at most
\begin{align}
 |\nabla^2u_i|\,|\nabla h|+|\nabla^2h-g|\,|Y_i|.\nonumber
\end{align}
The ball Poincar\'e inequality and \eqref{nm:approx} thus give
\begin{align}
 \int_{B_o(b/2)}\sum_i|\langle Y_i,\nabla h\rangle-u_i-c_i|^2\dd V\le CD.\nonumber
\end{align}
View $Y_i\otimes Y_i$ as an endomorphism using the metric. The squared norm of $I-\sum_iY_i\otimes Y_i$ equals $|Q-I|^2$ by equality of the singular values of a linear map and its adjoint. It follows for
\begin{align}
 X=\nabla h-\sum_i(u_i+c_i)Y_i\nonumber
\end{align}
that $\int_{B_o(b/2)}(|X|^2+|\nabla X|^2)\dd V\le CD$. For the first term add and subtract $\sum_i\langle Y_i,\nabla h\rangle Y_i$, and for the second differentiate the formula for $X$, using \eqref{nm:data} and \eqref{nm:approx}. Applying \eqref{vh:hodge} to a cutoff times $X^\flat$ gives $\int_{B_o(b')}\Ric(X,X)\dd V\le CD$. By positivity of $\Ric$, the expression for $X$ and \eqref{nm:data} yield
\begin{align}
 \int_{B_o(b')}(u_n+c_n)^2\Ric(Y_n,Y_n)\dd V\le CD.\label{nm:radial}
\end{align}

\smallskip\noindent\textit{An integrated identity in the coordinate variables.}
Write $\partial_i$ and $\Delta_{\mathbb R^n}$ for derivatives in the Euclidean variables. We claim that for each $i$ and each $\psi\in C_c^\infty((-6r,6r)^n)$,
\begin{align}
 \left|\int\sum_j\left(\Ric(Y_i,Y_j)-\tfrac12\delta_{ij}\sum_k\Ric(Y_k,Y_k)\right)(\partial_j\psi)(u)\dd V\right|\le C\|\psi\|_{C^3}D.\label{nm:bianchi}
\end{align}
All integrals of these coordinate tests are on $U_{6r}$. For a smooth test $\varphi$ with the same support condition, harmonicity and change of variables give respectively
\begin{align}
 \int\sum_j Q_{ij}(\partial_j\varphi)(u)\dd V=0,\qquad \int\sqrt{\det Q}\,(\partial_i\varphi)(u)\dd V=0.\nonumber
\end{align}
Put $B=Q-I$. Since $Q$ is bounded,
\begin{align}
 \left|\sqrt{\det Q}-1-\tfrac12\operatorname{tr}B\right|\le C|B|^2\nonumber
\end{align}
by Taylor expansion when $|B|\le1/2$ and boundedness otherwise. Subtract the two integrals with $\varphi=\Delta_{\mathbb R^n}\psi$. In the resulting linear terms use
\begin{align}
 (\partial_j\Delta_{\mathbb R^n}\psi)(u)=\Delta((\partial_j\psi)(u))-\sum_{a,k} B_{ak}(\partial_a\partial_k\partial_j\psi)(u),\nonumber
\end{align}
where the sum ranges over all coordinates. Both errors cost at most $C\|\psi\|_{C^3}\int |B|^2\dd V$. Integrate twice by parts to move the Laplacian onto $B_{ij}-\tfrac12\delta_{ij}\operatorname{tr}B$. Since
\begin{align}
 \Delta B_{ij}=2\Ric(Y_i,Y_j)+2\langle\nabla^2u_i,\nabla^2u_j\rangle,\nonumber
\end{align}
equation \eqref{nm:approx} proves \eqref{nm:bianchi}. This argument uses no inverse of the pointwise Gram matrix.

Choose a fixed smooth cutoff $0\le\zeta\le1$ supported in $(-6r,6r)^n$ equal to one on $[-3r,3r]^n$. In \eqref{nm:bianchi} use $i=n$ and $\psi(y)=(y_n+c_n)\zeta(y)^2$. The terms with $j<n$ are bounded by $CD$ by Cauchy--Schwarz for $\Ric$, \eqref{nm:data} and \eqref{nm:radial}. The part with $\sum_{k<n}\Ric(Y_k,Y_k)$ is bounded by $CD$ as well. Dropping the argument $u$ in the cutoff, we get
\begin{align}
 \tfrac12\int\zeta^2\Ric(Y_n,Y_n)\dd V &\le CD+\int |u_n+c_n|\zeta |\partial_n\zeta|\Ric(Y_n,Y_n)\dd V\nonumber\\
 &\le CD+\tfrac14\int\zeta^2\Ric(Y_n,Y_n)\dd V,\nonumber
\end{align}
where the last step uses \eqref{nm:radial}. Absorption proves the missing Ricci estimate. Together with \eqref{nm:approx} this proves \eqref{nm:conclusion}.
\end{proof}

\section{Summation over nested partitions}\label{tr:section}

Here $m=n-2\ge1$. Let $X$ be a totally bounded metric space with finite nonnegative Borel measures $\mu,\nu$. In the application $X$ is a relatively compact region with the ambient distance, and $\nu$ is supported in a smaller ball. Balls in this section are intersected with $X$. Assume that a ball of radius $4r$ contains at most $N$ points separated by distances at least $r$, for $0<r\le r_0$. For $0<\delta\le1$ suppose
\begin{align}
 \mu(B(y,r))\le C_0 r^m,\qquad \nu(B(y,r))\le\delta r^m\qquad(y\in X,\ 0<r\le (A+5)r_0),\label{tr:growth}
\end{align}
where $A\ge1$ is a fixed enlargement factor. Bounds with a fixed constant multiplying $\delta$ have the same proof.

Fix $C_*\ge1$, $0<\epsilon\le1/4$ and
\begin{align}
 0<\theta<\min\{1/8,(32C_*)^{-1}\},\qquad r_j=\theta^j r_0,\quad j\ge0.\nonumber
\end{align}
At each level $j$ take a fixed finite ordered $r_j$-separated net whose closed balls of radius $r_j$ cover $X$. Fix a common parameter $t\in[1,2]$, set $t_j=tr_j$ and assign each point to the first net point at distance at most $t_j$. The common refinement of these assignments through level $j$ is our partition at level $j$. Thus a piece $Q$ at level $j$ has diameter at most $4r_j$, and its children are the nonempty intersections with the next assignment. We distinguish identical sets on different levels by their level indices. Let $\nu\ge\nu_0\ge\nu_1\ge\cdots$ be fixed nonnegative Borel measures, independent of $t$. For a level-$j$ piece $Q$ write $r_Q=r_j$ and use $\nu_j$ on that piece. For $\nu_j(Q)>0$ choose $x_Q\in Q$ and write $B_Q=B(x_Q,A r_Q)$.

\begin{theorem}\label{tr:thm}
Suppose that for every $t\in[1,2]$ each level-$j$ piece with $\nu_j(Q)>0$ satisfies one of the following two alternatives.
\begin{itemize}
\item At most $C_*\theta^{1-m}$ children carry together at least $(1-\epsilon)\nu_j(Q)$ of the measure $\nu_j$, evaluated at the parent level.
\item There are $D_Q\ge0$ and finite nonnegative measures $e_Q,f_Q$ on $Q$ such that
\begin{align}
 \mu|_Q&\le e_Q+f_Q,\qquad e_Q(Q)\le C_1 D_Q r_Q^m,\nonumber\\
 \int_Q d(y,z)^{-m}\,df_Q(z)&\le C_1\frac{\mu(B_Q)+D_Qr_Q^m}{\nu_j(Q)}\qquad(y\in Q).\label{tr:hyp}
\end{align}
\end{itemize}
Call the pieces assigned to the first alternative thin and those assigned to the second thick. Suppose that the choices can be made so that, uniformly in $t$,
\begin{align}
 \sum_j\ \sum_{Q\ {\rm thick\ at}\ j}\nu_j(Q)D_Q\le H.\nonumber
\end{align}
Then
\begin{align}
 \sum_{j\ge0}r_j^{-m}\int_X\mu(B(y,r_j))\,d\nu_j(y) &\le C\mu(X)+C H+C\sqrt{\delta}\,\sqrt{\mu(X)\nu(X)}.\label{tr:conclusion}
\end{align}
Here $C$ depends only on $m,N,C_0,C_1,A,C_*,\theta$. When $\nu_j=\nu$ for all $j$, the same bound, with a changed constant, holds for the integral of $d(y,z)^{-m}$ on $d(y,z)<r_0$ against $d\mu(z)\,d\nu(y)$.
\end{theorem}

\begin{proof}
Work through an arbitrary finite level $J$, using also the children at level $J+1$ for the first alternative. Set
\begin{align}
 d_Q=\frac{\nu_j(Q)}{r_Q^m},\qquad s_Q=\sqrt{\mu(Q)\nu_j(Q)},\qquad Y_J=\sum_{j=0}^J\ \sum_{Q\ {\rm at}\ j} d_Q\mu(Q).\nonumber
\end{align}
By \eqref{tr:growth} one has $d_Q\le5^m\delta$ and $s_Q/r_Q^m\le 5^m\sqrt{C_0\delta}$. Pieces with $\nu_j(Q)=0$ have zero contribution to $Y_J$.

\smallskip
\noindent\textit{The thin pieces.}
For any piece let $\sigma_Q=s_Q-\sum_{Q'\ {\rm child\ of}\ Q}s_{Q'}$. Since $\nu_{j+1}\le\nu_j$, Cauchy--Schwarz gives $0\le\sigma_Q\le s_Q$. Telescoping and another application of Cauchy--Schwarz on the initial partition give
\begin{align}
 \sum_{j=0}^J\ \sum_{Q\ {\rm at}\ j}\sigma_Q\le\sqrt{\mu(X)\nu(X)}.\nonumber
\end{align}
For a thin piece let $\mathcal C$ be the collection of children in the first alternative. The sum of $s_{Q'}$ on the other children is at most $\sqrt\epsilon\,s_Q$. Consequently
\begin{align}
 (1-\sqrt\epsilon)s_Q&\le\sum_{Q'\in\mathcal C}s_{Q'}+\sigma_Q,\nonumber\\
 \frac{s_Q^2}{r_Q^m}&\le 8 C_*\theta \sum_{Q'\in\mathcal C}\frac{s_{Q'}^2}{r_{Q'}^m} +8\frac{s_Q}{r_Q^m}\sigma_Q.\nonumber
\end{align}
In the second line we used $r_{Q'}=\theta r_Q$ and $\sigma_Q^2\le s_Q\sigma_Q$. The contribution of the last level of children is at most $5^m\delta\mu(X)$, since they form a partition. Thus
\begin{align}
 \sum_{Q\ {\rm thin},\ j\le J}d_Q\mu(Q) \le 8C_*\theta\big(Y_J+5^m\delta\mu(X)\big)+8\cdot5^m\sqrt{C_0\delta}\,\sqrt{\mu(X)\nu(X)}.\label{tr:thin}
\end{align}
This estimate applies to any subcollection of thin pieces without hypotheses on the other pieces.

\smallskip
\noindent\textit{The thick pieces.}
Fix $L\ge5^m$. For $0\le j\le J$ put
\begin{align}
 h_j=\sum_{Q\ {\rm thick\ at}\ j}d_Q\mathbf 1_Q,\qquad P_j=\min\left\{L,\sum_{k=j}^J h_k\right\},\qquad P_{J+1}=0.\nonumber
\end{align}
Since $0\le h_j\le5^m\delta\le L$, we have
\begin{align}
 P_j-P_{j+1}=\min\{h_j,L-P_{j+1}\}\ge h_j(1-P_{j+1}/L).\nonumber
\end{align}
Summing and integrating against $\mu$ gives
\begin{align}
 \sum_{j=0}^J\int_X h_j\dd\mu\le L\mu(X)+\frac1L\sum_{j=0}^J\sum_{Q\ {\rm thick\ at}\ j}d_Q\int_Q P_{j+1}\dd\mu.\nonumber
\end{align}
For $z$ in a thick piece $Q$ at level $j$ and $j<k\le J$, the level-$k$ piece containing $z$ lies in $Q$ and has diameter at most $4r_k$. Since $\nu_k\le\nu_j$, this gives
\begin{align}
 h_k(z)\le r_k^{-m}\nu_j(\{y\in Q:d(y,z)\le4r_k\}).\nonumber
\end{align}
Use $P_{j+1}\le L$ against $e_Q$ and $P_{j+1}\le\sum_{k=j+1}^J h_k$ against $f_Q$. By Tonelli and \eqref{tr:hyp},
\begin{align}
 \int_Q P_{j+1}\dd\mu&\le L e_Q(Q)+\int_Q\int_Q\sum_{k=j+1}^J r_k^{-m}\mathbf 1_{\{d(y,z)\le4r_k\}}\dd f_Q(z)\dd\nu_j(y)\nonumber\\
 &\le C_1 L D_Q r_Q^m+\frac{4^m C_1}{1-\theta^m}\big(\mu(B_Q)+D_Qr_Q^m\big).\nonumber
\end{align}
Indeed the geometric sum is at most $4^m d(y,z)^{-m}/(1-\theta^m)$, with the right side interpreted as $+\infty$ on the diagonal. Substitution and $d_Qr_Q^m=\nu_j(Q)$ give
\begin{align}
 \sum_{Q\ {\rm thick},\ j\le J}d_Q\mu(Q)\le L\mu(X)+CH+\frac{C}{L}\sum_{Q\ {\rm thick},\ j\le J}d_Q\mu(B_Q).\label{tr:thick}
\end{align}
Here $C$ is independent of $L$.

\smallskip
\noindent\textit{The enlarged balls and the choice of partitions.}
Since $d(y,x_Q)\le4r_Q$ for $y\in Q$, for every partition we have
\begin{align}
 \sum_{Q\ {\rm thick},\ j\le J}d_Q\mu(B_Q)\le X_J:=\sum_{j=0}^J r_j^{-m}\int_X\mu(B(y,(A+4)r_j))\dd\nu_j(y).\label{tr:large}
\end{align}
Fix $y\in X$ and $0<p<1$. If the assignment at level $i\le j$ splits $B(y,p r_j)$, some net point within $3r_i$ of $y$ has distance to $y$ within $p r_j$ of $tr_i$. For each such net point this restricts $t$ to an interval of length at most $2p r_j/r_i$. There are at most $N$ such points at each level, so summing over $i\le j$ gives a total length at most $2Np/(1-\theta)$. Take $p=1/(8N)$. Outside these intervals the whole ball lies in the level-$j$ piece $Q_j(y)$ containing $y$. For any nonnegative Borel weight $w_j(y)$ independent of the assignments, it follows that
\begin{align}
 \int_1^2\!\int_X w_j(y)\mu(Q_j(y))\dd\nu_j(y)\dd t\ge\tfrac12\int_X w_j(y)\mu(B(y,p r_j))\dd\nu_j(y).\label{tr:padding}
\end{align}
The indicator that two points belong to the same piece is Borel in $t$ and the points by the finite distance tests defining the assignments. Thus Tonelli applies without any measurability assumption on the choices in \eqref{tr:hyp}.

Choose an integer $b\ge1$ with $(A+4)\theta^b\le p$. For $j\ge b$ we have $(A+4)r_j\le p r_{j-b}$ and $\nu_j\le\nu_{j-b}$. Apply \eqref{tr:padding} at level $j-b$ with weight $r_{j-b}^{-m}$, using $r_j^{-m}=\theta^{-bm}r_{j-b}^{-m}$. For $j<b$ interchange the two measures and use \eqref{tr:growth} for $\nu$. This gives
\begin{align}
 X_J\le 2\theta^{-bm}\int_1^2 Y_J\dd t+b(A+4)^m\delta\mu(X).\label{tr:expect}
\end{align}
Combining \eqref{tr:thin}, \eqref{tr:thick} and \eqref{tr:large} yields for every $t$
\begin{align}
 \tfrac34Y_J\le C(L+1)\mu(X)+CH+C\sqrt{\delta\mu(X)\nu(X)}+\frac C L X_J.\nonumber
\end{align}
Integrate in $t$ and substitute into \eqref{tr:expect}. Fix $L$ so large that the coefficient of $X_J$ on the right is at most $1/2$. Since $X_J$ dominates the first $J+1$ terms in \eqref{tr:conclusion}, monotone convergence proves the estimate. When $\nu_j=\nu$ and $0<d(y,z)<r_0$, the largest $j$ with $r_j>d(y,z)$ satisfies $r_j\le d(y,z)/\theta$. The last assertion follows by Tonelli, since both measures have no atoms by \eqref{tr:growth}.
\end{proof}

\section{The scalar integral on balls of almost maximal volume}\label{loc:new}

Use the minimum $E$ from \eqref{hp:energy}. Recall $m=n-2$ and put $c=1/32$. For any harmonic $n$-tuple $w$ on $B$ with mean Gram matrix at least $\sigma I$, $\sigma>0$, multiplication by its inverse square root and subtraction of the central values give
\begin{align}
 E(B)\le \sigma^{-1}\mathcal A(w)(B).\label{loc:test}
\end{align}
This follows from positivity of both quadratic forms in the energy.

\begin{theorem}\label{loc:thm}
There are $\epsilon(n)>0$ and $C(n)<\infty$ with the following property. Suppose $\Ric\ge0$ on $B_o(2)$ and $\Theta_o(1)\ge1-\epsilon(n)$. On every ball $B_x(t)\subset B_o(1/4)$ with $0<t\le1/4$,
\begin{align}
 \int_{B_x(ct)}R\dd V\le C(n) E(B_x(t)).\label{loc:main}
\end{align}
\end{theorem}

\subsection*{A potential and a bound for the variation of averages}
Suppose $\Ric\ge0$ on $B_y(b)$ and $w$ is a harmonic tuple of at most $n$ functions with bounded gradient there. Let $Q$ be its Gram matrix. For any unit vector $\xi$ we have
\begin{align}
 -(\Theta_y(a)-\Theta_y(b))\sup_{B_y(b)}\xi^tQ\xi&\le \xi^t\big(F_b(Q)-F_a(Q)\big)\xi\nonumber\\
 &\le \frac1{\omega_n}\int_a^b \mathcal A(w)(B_y(s))\,\frac{\dd s}{s^{m+1}}\qquad(0\le a<b).\label{loc:variation}
\end{align}
Indeed $0\le\tfrac12\Delta(\xi^tQ\xi)\dd V=d\mathcal A(\xi\cdot w)\le d\mathcal A(w)$. Integrate \eqref{loc:derivative} using \eqref{loc:volume} and $0\le s^2-d_y^2\le s^2$ on the ball. First integrate over compact subintervals of $(0,b)$, then use monotone convergence on each nonnegative term and continuity of the averages at the endpoints. The measure term is bounded by the volume difference times the indicated supremum.

Taking $H=\operatorname{tr}Q$ in \eqref{loc:derivative} and retaining the full kernel gives
\begin{align}
 \int_{B_y(b)}\frac{2d_y^{-m}-n b^{-m}+m d_y^2 b^{-n}}{nm\omega_n}\dd\mathcal A(w)\le\sup_{B_y(b)} H-H(y).\label{loc:kernel}
\end{align}
In fact the kernel is $\omega_n^{-1}\int_{d_y}^b(s^2-d_y^2)s^{-n-1}\dd s$ by Tonelli. The average is at most $\Theta_y(b)\sup H$ and the measure term at most $(1-\Theta_y(b))\sup H$. Restricting \eqref{loc:kernel} to $d_y<b/4$ gives
\begin{align}
 \int_{B_y(b/4)}d_y^{-m}\dd\mathcal A(w)\le\frac{nm\omega_n}{2-n4^{-m}}\left(\sup_{B_y(b)}H-H(y)\right).\label{loc:newton}
\end{align}

\subsection*{Maximization}
Suppose Theorem~\ref{loc:thm} fails. Take a sequence with $\Theta_o(1)\to1$ and with the supremum $M$ of the quotient in \eqref{loc:main} tending to infinity. The supremum is taken on each manifold over the indicated balls with finite positive minimum. If $E(B)=0$ the minimizing gradients are parallel and orthonormal, so $R=0$ on $B$. For each individual manifold $M$ is finite. Indeed take a minimizing tuple on $B=B_x(t)$. On $Q\ge I/2$ we have $R\le2\sum_i\Ric(\nabla u_i,\nabla u_i)$, while elsewhere $R\le 4(\sup_{\overline B_o(1/4)} R)|Q-I|^2$. Use \eqref{hp:normalized} on the inner ball and compactness.

Choose a ball with quotient at least $M/2$, rescale by its radius and denote it by $B_z(1)$. Let $u$ be a minimizing tuple there. Write $\lambda=M^{-1}R\,dV$ in these units. Then
\begin{align}
 \lambda(B_x(ct))&\le E(B_x(t))\qquad (B_x(t)\subset B_z(1),\ 0<t\le1),\label{loc:max}\\
 0<\mathcal A(u)(B_z(1))&\le 2\lambda(B_z(c)).\label{loc:base}
\end{align}
Indeed any indicated subball is admissible in the original scale, and the estimate is automatic when its minimum is zero or infinite.

There are numbers $\delta\downarrow0$ along the sequence such that for every $y\in B_z(1/2)$,
\begin{align}
 1-\Theta_y(s)&\le\delta\qquad(0<s\le1/2),\nonumber\\
 \lambda(B_y(s))&\le\delta s^m\quad(0<s\le c/16).\label{loc:small}
\end{align}
For the volume assertion use \eqref{vol:inside} before rescaling. The original centers lie in $B_o(1/4)$ and the radii are at most $1/8$. For the second assertion apply \eqref{hp:linear} at $y$ in units $8s/c\le1/2$. The required double ball lies in the original Ricci region. On the ball of radius $1/8$ in these units the mean Gram matrix is at least $I/2$ by Cauchy--Schwarz, so \eqref{loc:test} bounds the minimum by $C(n)(1-\Theta_y(8s/c))$. Rescale back and use \eqref{loc:max} on $B_y(s/c)\subset B_z(1)$. This gives \eqref{loc:small} after increasing $\delta$ by a dimensional factor. A bounded covering also gives $\lambda(B_z(c))\le C\delta$, so \eqref{loc:base} forces the initial energy to tend to zero. The mean value inequality for subharmonic squared gradients gives $|du|\le C(n)$ on $B_z(3/4)$. By \eqref{loc:newton}, at all points in $B_z(1/4)$ the potentials of $\mathcal A(u)$ restricted to $B_z(1/4)$ are uniformly bounded, using also \eqref{loc:base} away from the point.

\subsection*{Two local estimates}
For any $B_x(s)\subset B_z(1)$ with $s\le1$, let $w$ be a harmonic $n$-tuple there with mean Gram matrix $I$ and $s^{-m}\mathcal A(w)(B_x(s))\to0$. Then for all sufficiently large indices
\begin{align}
 \int_{B_x(cs)}R\,|dw_1\wedge\cdots\wedge dw_m|\dd V\le C(n)\mathcal A(w)(B_x(s)).\label{loc:firstweight}
\end{align}
Indeed work in units $s$. By \eqref{hp:normalized} on the half ball, the squared Gram error has integral bounded by $C\mathcal A(w)(B_x(1))$ in these units. All balls in question have volume ratios tending uniformly to one by \eqref{vol:inside} before the two rescalings. At every center in $B_x(c)$ apply Theorem~\ref{hp:thm} at scale $1/2$ after subtracting the central values. For a fixed $a>0$ with $3a\sqrt n<1/32$ the chart contains the coordinate box of radius $3a$ and the inner box of radius $a/2$ contains the metric ball of radius $a/8$. The outer box lies in $B_x(1/2)$. Apply \eqref{gs:weighted} at scale $a$ on a bounded covering obtained by separation and volume comparison, then rescale. In particular \eqref{loc:firstweight} applies to $u$ on $B_z(1)$.

For the second estimate use units $r$ at $x\in B_z(1/4)$ with $r$ small. Fix a dimensional $B\ge100$ with $cB/2>5$, to be increased below. Assume $B_x(2Br)\subset B_z(1)$ and $5r\le c/16$ in the original units. In the new units suppose $n-1$ harmonic functions and a smooth $h$ are given on $B_x(B)$ as in Theorem~\ref{nm:thm}, with mean Gram matrix $I$ on $B_x(B/2)$, $\Delta h=n$ and $|\nabla h|\le C B$ there. If the integral in \eqref{nm:data} over $B_x(B/2)$, with the two terms for $h$ multiplied by $B^{-2}$, is at most $D$, then in the original units
\begin{align}
 \lambda(B_x(5r))\le C D r^m.\label{loc:completion}
\end{align}
Indeed apply Theorem~\ref{nm:thm} at scale $B$, dividing the harmonic functions by $B$ and $h$ by $B^2$. By \eqref{nm:conclusion}, the completed tuple has energy at most $CD$ on a ball of radius $b(n)B$ in units $r$. Its mean Gram matrix is at least $I/2$ for small $D$ by that same estimate. Take $B$ with $c b(n) B>5$ and apply \eqref{loc:test} and \eqref{loc:max}. For $D$ above the fixed small threshold use \eqref{loc:small} directly. The constants here can depend on the gradient bound for $h/B$. In subsequent rescalings we return to the units of $B_z(1)$ for measures unless specified otherwise.

\subsection*{Volume differences on the pieces of a partition}
Fix the enlargement $A=10B$. We use the partitions of Section~\ref{tr:section} inside $B_z(1/4)$, with $\nu$ a restriction of $\lambda$ and $\nu_j=\nu$ at all levels. Denote a piece by $Q$ from now on, and write $x_Q\in Q$, $r=r_Q$. In the applications, for $\nu(Q)>0$ the ambient ball $B_{x_Q}(A r)$ lies in the region on which the harmonic functions are being used. Choose the upper bound for the initial radii so small that all balls in the following estimates are within the region of \eqref{loc:small} for the respective estimates. The packing constant $N$ in Section~\ref{tr:section} is dimensional by volume comparison.

Take $\epsilon=1/4$ in the definition of thin pieces. There is a dimensional $C_*$, chosen before $\theta$, such that the following assertion holds for each fixed sufficiently small $\theta$ and all sufficiently large indices of the sequence. Use the first alternative of Theorem~\ref{tr:thm} whenever possible. For each remaining piece with $\nu(Q)>0$ set
\begin{align}
 D_Q=\frac{1}{\nu(Q)}\int_Q\big(\Theta_y(r)-\Theta_y(1000B r)\big)\dd\nu(y).\label{loc:drop}
\end{align}
There are $m$ harmonic functions $h_1,\ldots,h_m$ on $B_{x_Q}(2B r)$ and a smooth function $h$ there with $\Delta h=n$, for which
\begin{align}
 &\fint_{B_{x_Q}(Br/2)}\langle\nabla h_i,\nabla h_j\rangle\dd V=\delta_{ij},\nonumber\\
 &\sup_{B_{x_Q}(B r)}\Big(\sum_i|\nabla h_i|+(B r)^{-1}|\nabla h|\Big)\le C,\nonumber\\
 &\mathcal A((h_i)_{i=1}^m)(B_{x_Q}(B r))\nonumber\\
 &\qquad+(B r)^{-2}\int_{B_{x_Q}(B r)}\big(|\nabla^2h-g|^2+\Ric(\nabla h,\nabla h)\big)\dd V\le C D_Q r^m.\label{loc:centers}
\end{align}
Here the constants may depend on $\theta$. For every partition,
\begin{align}
 0\le D_Q\le\delta,\qquad \sum_{Q\ {\rm thick}}\nu(Q)D_Q\le C(B,\theta)\delta\nu(X).\label{loc:sumdrop}
\end{align}
Indeed for each point the intervals $[r_j,1000B r_j]$ have bounded multiplicity on the logarithmic scale. Use monotonicity and \eqref{loc:small} in the integral against $\nu$.

We give a selection argument for \eqref{loc:centers} which will also apply without almost maximal volume. Work in units $r$, with hypotheses as in Section~\ref{prep:centers} at $x_Q$. In particular suppose $\Vol B_{x_Q}(1)\ge v_0>0$ and $D_Q$ tends uniformly to zero. The constant $C_*$ can be taken to depend only on $n$. Retain the points of $Q$ at which the drop in \eqref{loc:drop} is at most $8D_Q$. These carry at least $7\nu(Q)/8$, including when $D_Q=0$.

Take a maximal $\theta$-separated set of retained points. Its cardinality is bounded in terms of $n,\theta$ by comparison. A ball of radius $\theta$ containing retained points meets only a dimensional number of children on these points since their assigning net centers are $\theta$-separated and within $3\theta$ of its center. Thus on a thick piece the separated set has more than $c(n)C_*\theta^{1-m}$ elements.

Choose $C_*$ so that this count exceeds $(1+72/\theta)^{m-1}$. By \eqref{p:matrix} with $k=m$ and $U=B_{x_Q}(B/2)$, we can choose $p_0,\ldots,p_m$ with mean Gram matrix of the differences bounded below by $\theta^2 I/(64m)$. Indeed $\sigma_p(\Omega)\le C D_Q$ for every retained point, uniformly small for fixed $\theta$. This choice works also on any set of sufficiently many separated points in $B_{x_Q}(4)$ with uniformly small drops.

Take $h=H_{p_0}$ and normalize the differences by the inverse square root of their mean Gram matrix. The gradient bounds and \eqref{vh:hess} give \eqref{loc:centers}, since the differences are harmonic and the metric terms in their Hessians cancel. When returning to the original units multiply the normalized differences by $r$ and $h$ by $r^2$. The exterior point and domain required for the replacements were justified in Section~\ref{prep:centers}. Here all volume hypotheses follow from \eqref{loc:small} for sufficiently small initial radii.

\subsection*{Comparison with a fixed harmonic tuple}
We show how the second alternative of Theorem~\ref{tr:thm} follows on every thick piece. Let $w$ be a fixed harmonic tuple with at most $n$ components and bounded gradient on a neighborhood of the balls in use. Take $\mu=\mathcal A(w)|_X$, where $B_{x_Q}(A r_Q)\subset X$ for the pieces of positive $\nu$-measure. In particular the restriction does not remove any part of the energy in those balls. Constants can depend on the gradient bound.

Write $r=r_Q$ and use $h_i,h$ from \eqref{loc:centers}. For each component $w_j$ set
\begin{align}
 b_{ji}&=\fint_{B_{x_Q}(B r/2)}\langle\nabla w_j,\nabla h_i\rangle\dd V,\qquad T_j=w_j-\sum_{i=1}^m b_{ji}h_i,\nonumber\\
 a_j^2&=\fint_{B_{x_Q}(B r/2)}|\nabla T_j|^2\dd V .\nonumber
\end{align}
The coefficients and $a_j$ are bounded by a fixed constant. We claim
\begin{align}
 a_j^2\nu(Q)\le C\big(\mu(B_Q)+D_Qr^m\big).\label{loc:angle}
\end{align}
For $a_j>0$, the $m+1=n-1$ harmonic functions $h_1,\ldots,h_m,T_j/a_j$ have exactly identity mean Gram matrix on $B_{x_Q}(B r/2)$. In units $r$ the scaled integral used in \eqref{loc:completion} is bounded by
\begin{align}
 C(1+a_j^{-2})\big(r^{-m}\mu(B_Q)+D_Q\big).\nonumber
\end{align}
This uses the quadratic form inequality for the nonnegative Ricci tensor as well as the Hessian bound. The function $h$ provides the additional Poisson equation there. Since $\nu(Q)\le\lambda(B_{x_Q}(5r))$, \eqref{loc:completion} proves \eqref{loc:angle}. When $a_j=0$ the claim is immediate.

Apply \eqref{pre:mean} to the subharmonic function $|\nabla T_j|^2$ to obtain
\begin{align}
 \sup_{B_{x_Q}(B r/4)}|\nabla T_j|^2\le C a_j^2.\nonumber
\end{align}
For $y\in Q$, apply \eqref{loc:newton} on $B_y(20r)$, contained in that ball by the choice of $B$ (increase $B$ if necessary). Since $Q\subset B_y(5r)$, this yields
\begin{align}
 \int_Q d_y^{-m}\dd\mathcal A(T)\le C\sum_j a_j^2 \le C\frac{\mu(B_Q)+D_Qr^m}{\nu(Q)} .\label{loc:residual}
\end{align}
Finally $\mu|_Q\le C\mathcal A((h_i)_{i=1}^m)|_Q+2\mathcal A(T)|_Q$ by the decomposition of $w_j$. The two measures on the right satisfy \eqref{tr:hyp} by \eqref{loc:centers} and \eqref{loc:residual}. Under the growth hypotheses, \eqref{tr:conclusion} and \eqref{loc:sumdrop} together with $2\sqrt{\delta\mu(X)\nu(X)}\le\mu(X)+\delta\nu(X)$ give
\begin{align}
 \iint_{d(y,x)<r_0} d(y,x)^{-m}\dd\mu(x)\dd\nu(y) \le C\left(\mu(X)+\delta\nu(X)\right).\label{loc:interaction}
\end{align}
Here $C$ depends only on $n,\theta$ and the gradient bound.

\subsection*{Selection by the averaged Gram matrix}
First use $X=B_z(1/4)$, $\mu=\mathcal A(u)|_X$, $\nu=\lambda|_{B_z(c)}$, and write $V=\nu(X)>0$. Thus $\mu(X)\le2V$ and $V\le C\delta$. The bound \eqref{loc:newton} gives
\begin{align}
 \sup_{y\in X}\int_X d_y^{-m}\dd\mu\le C,\qquad \mu(B_y(s)\cap X)\le C s^m.\label{loc:firstpotential}
\end{align}
Fix $\rho>0$ depending only on $n,B$ small enough that $1000B\rho<c/32$. Take $p=1/(8N)$ as in Section~\ref{tr:section}. Here the matrix $H$ is the Gram matrix of $u$ and the center in $F_s$ is $y$. Take
\begin{align}
 w(y,r)=\mathbf 1_{\{F_{pr}(H)\ge I/2\}}.\nonumber
\end{align}
This function is Borel by continuity at positive radii. Our purpose is to find a thick piece $Q$ with $w(y,r_Q)=1$ for at least one $y\in Q\cap B_z(c)$, and with
\begin{align}
 \mu(B_Q)\le K\nu(Q),\qquad D_Q r_Q^m\le \delta^{1/2}\nu(Q),\qquad \nu(Q)>0,\label{loc:choice}
\end{align}
where $x_Q\in Q\cap B_z(c)$ in the definition of $B_Q$, and $K$ is a fixed large constant. In particular $Q\subset B_Q$ since $A>4$. The bound on $\rho$ ensures that every ball of radius at most $1000B r_Q$ about such a center or a point in its piece lies in $B_z(1/4)$. The same containment holds on the smaller scales below.

For $y\in B_z(c)$ one has $F_{p\rho}(H)\to I$ uniformly by \eqref{loc:base}, \eqref{hp:normalized}, \eqref{loc:small} and Cauchy--Schwarz at this fixed scale. By \eqref{loc:firstweight} and \eqref{loc:base},
\begin{align}
 \nu\{y:H(y)\ge I/4\}\le C M^{-1}V,\nonumber
\end{align}
since the indicated $m$-dimensional Jacobian there is at least $2^{-m}$. At each other point of $B_z(c)$, take the largest $s\le p\rho$ such that the least eigenvalue of $F_s(H)$ equals $1/2$. Such $s>0$ exists for large indices by continuity down to zero. On $[s,p\rho]$ the least eigenvalue is at least $1/2$. Test \eqref{loc:variation} on a unit eigenvector for the least eigenvalue at $s$. Since $F_{p\rho}(H)\ge 3I/4$ for large indices,
\begin{align}
 \int_{s/p}^\rho\mu(B_y(pr))\frac{dr}{r^{m+1}}=p^m\int_s^{p\rho}\mu(B_y(t))\frac{dt}{t^{m+1}}\ge p^m\omega_n/4=:c_1.\nonumber
\end{align}
This lower bound is independent of $\theta$. On $[s/p,\rho]$ we have $w(y,r)=1$. For $0<\theta<\min\{1/8,(32C_*)^{-1}\}$ use the radii $r_j=\rho\theta^{j+a}$, $0\le a\le1$. By Tonelli and the change of variable $r=\rho\theta^{j+a}$,
\begin{align}
 &\int_0^1\sum_{j\ge0}r_j^{-m}\int_X w(y,r_j)\mu(B_y(pr_j))\dd\nu(y)\dd a\nonumber\\
 &\qquad=\frac1{|\log\theta|}\int_X\int_0^\rho w(y,r)\mu(B_y(pr))\frac{\dd r}{r^{m+1}}\dd\nu(y)\ge\frac{c_1 V}{2|\log\theta|}.\nonumber
\end{align}
Indeed the preceding lower bound holds on a set of $\nu$-mass at least $V/2$ for large indices. Fix an $a$ for which the sum is at least $c_1 V/(2|\log\theta|)$ and then choose the nets for $r_0=\rho\theta^a$. Applying \eqref{tr:padding} and summing gives, with $c_2=c_1/4$,
\begin{align}
 \int_1^2\sum_{j\ge0}r_j^{-m}\int_X w(y,r_j)\mu(Q_j(y))\dd\nu(y)\dd t\ge\frac{c_2 V}{|\log\theta|}.\label{loc:lower}
\end{align}

For every partition, the sum $Y_\infty=\sum_Q r_Q^{-m}\nu(Q)\mu(Q)$ is at most $C V$, uniformly for $\theta<1/8$. Indeed the kernel obtained by summing over pieces containing both points is bounded by $4^m d(y,x)^{-m}/(1-\theta^m)$, so use \eqref{loc:firstpotential}. The contribution of thin pieces is therefore at most
\begin{align}
 C_3\theta V+C_4\sqrt\delta V \nonumber
\end{align}
by \eqref{tr:thin}. Here $C_3,C_4$ are independent of $\theta$. Fix $\theta$ sufficiently small in terms of the dimensional constants, including $C_*$, that $C_3\theta<c_2/(4|\log\theta|)$. From this point on constants can depend on $\theta$. Pieces for which $\mu(B_Q)>K\nu(Q)$ contribute at most
\begin{align}
 K^{-1}\sum_Q r_Q^{-m}\mu(B_Q)\mu(Q) &\le K^{-1}\sum_{j\ge0}r_j^{-m}\int_X\mu(B_y((A+4)r_j))\dd\mu(y)\nonumber\\
 &\le C K^{-1} V.\nonumber
\end{align}
We sum only over pieces of positive $\nu$-measure in the first sum. The last inequality follows by summing the geometric series for each pair and applying \eqref{loc:firstpotential}. Fix $K$ so large that this is below $c_2 V/(4|\log\theta|)$. For the remaining thick pieces failing the second inequality in \eqref{loc:choice}, $\mu(Q)/r_Q^m\le K\nu(Q)/r_Q^m<K\delta^{-1/2}D_Q$, so their contribution is at most $CK\delta^{1/2} V$ by \eqref{loc:sumdrop}.

All these upper bounds apply also to the contributions with $w$ inserted. If no desired piece existed, the integrand in the $t$-integral in \eqref{loc:lower} would be bounded by the sum of the three bounds on every partition. This contradicts \eqref{loc:lower} for sufficiently large indices. Thus the asserted choice is possible. In particular no measurable selection of the points or of the piece as the partition varies is required.

\subsection*{A second application with $m$ harmonic functions}
Denote the chosen piece by $Q_*$, its center by $x$ and its radius by $r$. Write $V_*=\nu(Q_*)$, and let $h_1,\ldots,h_m$ be the functions of \eqref{loc:centers} for this piece. In particular,
\begin{align}
 \mathcal A((h_i)_{i=1}^m)(B_x(B r))\le C\sqrt\delta V_*,\nonumber\\
 \mathcal A(u)(B_x(B r))\le K V_*,\qquad 0<V_*\le 5^m\delta r^m.\label{loc:restart}
\end{align}
We first verify
\begin{align}
 \int_{Q_*} R\,|dh_1\wedge\cdots\wedge dh_m|\dd V\le C(K+1)V_*.\label{loc:wrestart}
\end{align}
The mean Gram matrix of $u$ on $B_x(B r/2)$ is bounded below by a fixed positive multiple of $I$. In fact some $y\in Q_*$ satisfies $F_{pr}(H)\ge I/2$. The support of this average is in $B_x(B r/2)$ and its density is bounded above by $C(pr)^{-n}$. The upper Gram bound follows from $|du|\le C$. Give linear combinations of gradients the inner product obtained by averaging on $B_x(B r/2)$. The $n$ gradients of $u$ are independent in this inner product. In their span, the conditions of orthogonality to the $m$ gradients of $h_i$ leave dimension at least two. Choose two orthonormal combinations there. Their coefficients in the original tuple are bounded by the lower Gram bound. The $h_i$ followed by these two combinations of the $u_j$ have mean Gram matrix $I$ by \eqref{loc:centers}. Their combined energy $\mathcal A$ on $B_x(B r)$ is bounded by $C(K+1)V_*$, which after division by $r^m$ tends to zero by \eqref{loc:restart}. Apply \eqref{loc:firstweight} at $s=Br/2$ in the original units, recalling that $cB/2>5$. This proves \eqref{loc:wrestart}, since $Q_*\subset B_x(5r)$.

Now set
\begin{align}
 X'=B_x(B r/2),\qquad \mu'=\mathcal A((h_i)_{i=1}^m)|_{X'},\qquad \nu'=\nu|_{Q_*}.\nonumber
\end{align}
Use fresh partitions of $X'$ at initial radius $r_0=\rho r$, with the already fixed $\theta$. The measures meet the growth conditions by \eqref{loc:small} and \eqref{loc:newton} applied to the bounded gradients in \eqref{loc:centers}. In detail, at centers in $X'$ one may take $b=B r/3$ in \eqref{loc:newton}, and $(A+5)\rho r<B r/12$. All pieces of positive $\nu'$-measure can be centered in $Q_*$ and their enlarged balls are contained in $X'$. The volume differences in \eqref{loc:drop} use $\nu'$, and \eqref{loc:sumdrop} holds with the same constants. In \eqref{loc:interaction} use the fixed harmonic tuple $(h_i)_{i=1}^m$ chosen on $Q_*$. The comparison functions used to prove \eqref{loc:interaction} are chosen separately on the new pieces. Thus
\begin{align}
 \iint_{d(y,z')<\rho r}d(y,z')^{-m}\dd\mu'(z')\dd\nu'(y) \le C\big(\sqrt\delta\big)V_*.\label{loc:upper}
\end{align}

Let $H'$ be the Gram matrix of these fixed $m$ functions. It has mean $I$ on $X'$ and, by Poincar\'e, the gradient bound and \eqref{loc:restart},
\begin{align}
 \fint_{X'}|H'-I|^2\dd V\le C r^{-m}\mathcal A((h_i)_{i=1}^m)(B_x(B r))\le C\delta^{3/2}.\nonumber
\end{align}
It follows that $F_{\rho r}(H')\to I$ uniformly at centers $y\in Q_*$ by \eqref{loc:volume} and Cauchy--Schwarz, since $\rho$ is fixed. On the other hand \eqref{loc:wrestart} gives
\begin{align}
 \nu'\{y:H'(y)\ge I/4\}\le C(K+1)M^{-1}V_*.\nonumber
\end{align}
At every other $y\in Q_*$ test \eqref{loc:variation} on a unit eigenvector for the least eigenvalue at zero. Since $F_{\rho r}(H')\ge3I/4$ for large indices, we obtain
\begin{align}
 c_3:=\omega_n/2\le\int_0^{\rho r}s^{-m}\mu'(B_y(s))\frac{ds}{s} \le \frac1m\int_{B_y(\rho r)} d_y^{-m}\dd\mu'.\nonumber
\end{align}
The upper inequality follows by Tonelli. Integrating against $\nu'$ and applying \eqref{loc:upper} gives
\begin{align}
 m c_3\big(1-C(K+1)M^{-1}\big)V_* \le C\big(\sqrt\delta\big)V_* .\nonumber
\end{align}
Divide by $V_*>0$ at each index before passing to the limit. The left coefficient tends to $m c_3>0$ since $M\to\infty$, while the right coefficient tends to zero. This proves Theorem~\ref{loc:thm}. \hfill$\square$

\section{A bound by volume differences at $n-1$ points}\label{vh:sec}
The following criterion involves only distances, volumes and a lower Ricci bound. No regularity of the distance functions at the center is required.

\begin{proposition}\label{vh:main}
Fix $L\ge100n$, $v_0>0$, $\sigma>0$ and put $A=1000L$. There are $0<\lambda<1/8$, $\epsilon>0$ and $C<\infty$ depending only on $n,L,v_0,\sigma$ with the following property. Suppose $\Ric\ge0$ on $B_x(4Ar)$, $\Vol B_x(r)\ge v_0r^n$ and $p_1,\ldots,p_{n-1}\in\overline B_x(Lr)$ satisfy
\begin{align}
 \left(\frac{d(x,p_i)^2+d(x,p_j)^2-d(p_i,p_j)^2}{2}\right)_{i,j=1}^{n-1}\ge\sigma r^2 I.\label{centers:ind}
\end{align}
If the sum on the right below is at most $\epsilon$, then
\begin{align}
 r^{2-n}\int_{B_x(\lambda r/2)}R\dd V\le C\sum_{i=1}^{n-1}\big(\Theta_{p_i}(r/A)-\Theta_{p_i}(Ar)\big).\label{centers:local}
\end{align}
\end{proposition}

Rescale to $r=1$ and denote the sum in \eqref{centers:local} by $D$. All constants in the proof may depend on $n,L,v_0,\sigma$. We decrease the threshold for $D$ finitely many times. Apply Section~\ref{prep:centers} with $B=L$. On $\Omega=B_x(40L)$ let $h_i=H_{p_i}$ be the replacements of $f_i=d_{p_i}^2/2$. Equations \eqref{vh:poisson} and \eqref{vh:hess} hold with right sides $CD$ through radius $30L$.

\subsection*{The matrix of distances}
Put $B=(\langle\nabla h_i,\nabla h_j\rangle)_{i,j=1}^{n-1}$ and let $B_0$ denote the matrix in \eqref{centers:ind}. On $B_x(2L)$ we have
\begin{align}
 B_{ij}=h_i+h_j-\tfrac12d(p_i,p_j)^2+\beta_{ij},\qquad \int |\beta_{ij}|^2\dd V\le C D^{2/(n+2)}.\label{vh:metric}
\end{align}
Indeed polarize using \eqref{p:eik} and \eqref{p:distance}. Also $\nabla \beta_{ij}=(\nabla^2h_i-g)(\nabla h_j,\cdot)+(\nabla^2h_j-g)(\nabla h_i,\cdot)$, so the integral of $|\beta_{ij}-\overline \beta_{ij}|^2$ on this ball is at most $CD$ by \eqref{pre:poin} on the same ball. Here the bar denotes its mean. Fix $0<b_0<1/8$ small enough that on $B_x(b_0)$ the matrix $(h_i+h_j-d(p_i,p_j)^2/2+\overline \beta_{ij})$ differs from $B_0$ in norm by less than $\sigma/4$ for small $D$. This follows from the gradient bound, \eqref{p:eik} at $x$ and \eqref{vh:metric}. Consequently
\begin{align}
 \Vol\{z\in B_x(b_0):B(z)\not\ge \sigma I/2\}\le CD.\label{vh:rank}
\end{align}

We also need a fixed $\lambda<b_0/4$ with $\Theta_x(\lambda)\ge1-\epsilon_0$, for any prescribed small dimensional $\epsilon_0>0$. Use $0<t<b_0/10$ as length unit and consider $t^{-1}B_0^{-1/2}(h_i)_{i=1}^{n-1}$. Its gradient is bounded independently of $t$. On the ball of radius ten in these units the sum of the squared Gram error integral and the squared Hessian integral is at most
\begin{align}
 C\left(t^2+t^{-n}D^{2/(n+2)}+t^{2-n}D\right).\nonumber
\end{align}
Indeed the first term comes from variation of the $h_i$ by at most $Ct$ in \eqref{vh:metric} and from the metric part of their Hessians. The uniform errors at $x$ are bounded by \eqref{p:eik}, and the other terms follow by rescaling \eqref{vh:metric} and \eqref{vh:hess}.

Let $\eta$ be the threshold in Lemma~\ref{p:parity} for accuracy $\epsilon_0$, with parameter $L$ in place of $B$, the preceding gradient bound and the volume lower bound from comparison. Choose $t_0<b_0/10$ with $Ct_0^2<\eta/4$, an integer $N>2/\eta$ and $t_j=t_0(1000L)^{-j}$ for $1\le j\le N$. At all these radii the displayed error is less than $\eta/2$ if $D$ is small enough. Since
\begin{align}
 \sum_{j=1}^N\big(\Theta_x(t_j)-\Theta_x(1000Lt_j)\big)=\Theta_x(t_N)-\Theta_x(t_0)\le1,\nonumber
\end{align}
at least one difference is less than $\eta/2$. Lemma~\ref{p:parity} there and comparison give the assertion at $\lambda=t_N$. Choose $\epsilon_0$ small enough that \eqref{vol:inside} at scale $\lambda$ gives the hypotheses of Section~\ref{forms} and Theorem~\ref{loc:thm} at scale $\lambda/4$ about every $o\in B_x(\lambda/2)$.

\subsection*{The Gram matrix of the squared distance replacements}
We will show
\begin{align}
 \int_{B_x(b_0)\cap\{B>\sigma I/4\}} R\dd V\le C D.\label{vh:last}
\end{align}

Use $h=h_{n-1}$ and $m=n-2$ harmonic functions $z_a$ obtained from $h_i-h$, $1\le i\le m$, by a constant invertible linear transformation and translation. Normalize the mean Gram matrix of their gradients on $B_x(12L)$ to be $I$ and the averages of $\langle\nabla z_a,\nabla h\rangle-z_a$ there to be zero. The transformation and its inverse are bounded by \eqref{vh:rank}, volume comparison and the gradient bound. Indeed on a set of volume at least $c>0$ in $B_x(b)$ every combination of the differences with unit coefficients has squared gradient at least $\sigma/2$. For $i,j\in\{1,\ldots,m,h\}$ put $w=(z,h)$, $Y_i=\nabla w_i$, $F_i=\nabla^2w_i-\delta_{ih}g$ and
\begin{align}
 G^{ij}=\langle Y_i,Y_j\rangle,\qquad G_0=\begin{pmatrix}I&z\\ z^t&2h\end{pmatrix},\qquad b=G-G_0(w). \nonumber
\end{align}
The entries of $G$ and $w$ are bounded on $B_x(12L)$. On this ball
\begin{align}
 \int \left(|b|^2+|\nabla b|^2+|\Delta b|+\sum_i(|F_i|^2+\Ric(Y_i,Y_i))\right)\dd V\le C D.\label{vh:errors}
\end{align}
Indeed $\nabla b^{ij}=F_i(Y_j,\cdot)+F_j(Y_i,\cdot)$,
$\Delta b^{ij}=2F_i:F_j+2\Ric(Y_i,Y_j)$, with the colon denoting the metric inner product. Use \eqref{vh:hess}, positivity of $\Ric$ and Poincar\'e on $B_x(12L)$ for the entries of zero average. For the remaining entry we use $|\nabla f_{n-1}|^2=2f_{n-1}$ almost everywhere. Thus $|b^{hh}|\le C|\nabla(h-f_{n-1})|+2|h-f_{n-1}|$, whose squared integral is bounded by $CD$ by \eqref{vh:poisson} and boundedness of the functions.

We use tests of the form $P(z,h)\varphi(h)$, with $P$ polynomial and $\varphi$ smooth and compactly supported in $(-1,8L^2)$. Pullbacks are integrated on $B_x(12L)$ and vanish near its boundary. In fact $h$ differs from $d_{p_{n-1}}^2/2$ uniformly by less than $1/2$ there for $D$ small. This follows from the $L^1$ estimate, the Lipschitz bounds and uniform volume lower bounds at fixed small radii. For instance, on $d_x\ge 11L$ we have $h\ge 50L^2-1/2$, whereas on $B_x(1)$ we have $-1/2<h\le (L+1)^2/2+1/2<2L^2$. In comparisons below a scalar error bounded by $C D$ may have a constant depending on finitely many fixed tests. All the tests will be chosen independently of the metric.

\subsection*{The remaining Ricci contraction}
Define a skew endomorphism $J$ and a vector field $Z$ in a local orientation by
\begin{align}
 (JV)^\flat=*(dz_1\wedge\cdots\wedge dz_m\wedge V^\flat),\qquad Z=JY_h.\nonumber
\end{align}
All expressions in the integrals are unchanged by reversing orientation. Equivalently, on a nonorientable domain one may calculate on the orientation double cover and divide the integrals by two. The two-form of $J$ is coclosed because its Hodge dual is closed. Thus $\sum_i(\nabla_{e_i}J)e_i=0$ in any orthonormal frame, and $\operatorname{div}Z=0$ by skew symmetry. We have
\begin{align}
 |J|^2=2\det(G^{ab})_{a,b\le m},\qquad |Z|^2=\det G,\qquad \int|\nabla Z-J|^2\dd V\le CD.\nonumber
\end{align}
Here $|J|$ is the endomorphism norm induced by the tensor inner product. The last inequality follows by differentiating the wedge and using $\nabla Y_h=I+F_h^\sharp$ and \eqref{vh:errors}.

Fix a smooth profile $\varphi$ supported in $(-1,8L^2)$, evaluated at $h$. We prove
\begin{align}
 \left|\int\varphi\Ric(Z,Z)\dd V\right|\le C_\varphi D.\label{angle:ric}
\end{align}
In this calculation write $\simeq$ between integrals when their difference is bounded by $C_\varphi D$. Commutation of derivatives and $\operatorname{div}Z=0$ give
\begin{align}
 \operatorname{div}(\nabla_Z Z)&=\Ric(Z,Z)+\operatorname{tr}((\nabla Z)^2),\nonumber\\
 -\operatorname{tr}((\nabla Z)^2)&=2\langle J,\nabla Z\rangle-|J|^2-\operatorname{tr}((\nabla Z-J)^2).\nonumber
\end{align}
Since $\operatorname{div}(-JZ)=\langle J,\nabla Z\rangle$ and $\langle Y_h,-JZ\rangle=|Z|^2$, we have
\begin{align}
 \int\varphi\langle J,\nabla Z\rangle\dd V=-\int\varphi'|Z|^2\dd V.\nonumber
\end{align}
Using $\langle Y_h,\nabla_Z Z\rangle=-\nabla^2h(Z,Z)$ and $|\operatorname{tr}((\nabla Z-J)^2)|\le|\nabla Z-J|^2$, integration by parts gives
\begin{align}
 \int\varphi\Ric(Z,Z)\dd V\simeq\int\big(-2\varphi\det(G^{ab})-\varphi'\det G+\varphi' F_h(Z,Z)\big)\dd V.\label{angle:one}
\end{align}

Put $s=|z|^2$, $t=2h-s$, $P_{ab}=t\delta_{ab}+z_a z_b$. Sum repeated $a,b$ from $1$ to $m$ and $i,j$ over $1,\ldots,m,h$, keeping the index $h$ fixed. Since $\det G_0=t$ and
\begin{align}
 \operatorname{adj}G_0=\begin{pmatrix}P&-z\\-z^t&1\end{pmatrix},\nonumber
\end{align}
the two determinants in \eqref{angle:one} are $1+b^{aa}$ and $t+P_{ab}b^{ab}-2z_a b^{ah}+b^{hh}$ up to errors at most $C|b|^2$. Pointwise,
\begin{align}
 Z\otimes Z=(\det G)g^{-1}-(\operatorname{adj}G)_{ij}Y_i\otimes Y_j.\label{angle:proj}
\end{align}
At full rank this is the orthogonal projection onto the last line times $\det G$. Continuity gives the formula at every rank. Contract with $F_h$, using its zero trace and $|\operatorname{adj}G-\operatorname{adj}G_0|\le C|b|$. All terms involving $b^{hh}$ or $2F_h(Y_h,Y_i)=Y_i b^{hh}$ cost at most $CD$ after integration. Indeed, \eqref{vh:poisson} gives $\int|b^{hh}|\dd V\le CD$, and integration by parts on $Y_i b^{hh}$ differentiates only bounded test coefficients with bounded first derivatives, since $\operatorname{div}Y_i=n\delta_{ih}$. Therefore
\begin{align}
 \int\varphi'F_h(Z,Z)\dd V&\simeq-\int\varphi'P_{ab}F_h(Y_a,Y_b)\dd V\nonumber\\
 &=\int\varphi'P_{ab}\big(\tfrac12 Y_h b^{ab}-Y_a b^{bh}\big)\dd V.\nonumber
\end{align}
The second equality follows by differentiating the three Gram entries and using symmetry of the Hessians. Integrate by parts, replacing $Y_iw_j$ by $(G_0)_{ij}$ in the derivatives of the coefficients. The resulting errors are bounded by $C_\varphi|b|^2$. To this accuracy $Y_aP_{ab}=(m+1)z_b$, $Y_hP_{ab}=2P_{ab}$ and $z_aP_{ab}=2hz_b$. Substituting in \eqref{angle:one} yields
\begin{align}
 \int\varphi\Ric(Z,Z)\dd V&\simeq\int\Big(-2\varphi-t\varphi'-2\varphi b^{aa}\nonumber\\
 &\quad-\tfrac12P_{ab}b^{ab}\big((n+4)\varphi'+2h\varphi''\big)\nonumber\\
 &\quad+z_a b^{ah}\big((n+1)\varphi'+2h\varphi''\big)\Big)\dd V.\nonumber
\end{align}
Add the integral of the divergence of
\begin{align}
 \big((m+1)\varphi+s\varphi'\big)Y_h-\big((n+1)\varphi+2h\varphi'\big)z_aY_a.\nonumber
\end{align}
Indeed $Y_hs=2(s+z_a b^{ah})$ and $\operatorname{div}(z_aY_a)=m+b^{aa}$, so its divergence, up to a bounded multiple of $b^{hh}$, is
\begin{align}
 2\varphi+t\varphi'-\big((n+1)\varphi+2h\varphi'\big)b^{aa}-\big((n+1)\varphi'+2h\varphi''\big)z_a b^{ah}.\nonumber
\end{align}
Let $\Phi(h)=-\int_h^\infty\varphi(u)\dd u$. The chain rule and $\Delta P_{ab}=6\delta_{ab}+2b^{ab}-2\delta_{ab}\sum_c b^{cc}$ give
\begin{align}
 |\Delta\Phi-n\varphi-2h\varphi'|&\le C_\varphi|b|,\nonumber\\
 |\Delta(P_{ab}\varphi)-6\delta_{ab}\varphi-P_{ab}((n+4)\varphi'+2h\varphi'')|&\le C_\varphi|b|.\nonumber
\end{align}
Consequently
\begin{align}
 \int\varphi\Ric(Z,Z)\dd V\simeq-\int b^{ab}\Delta\big(\tfrac12P_{ab}\varphi+\delta_{ab}\Phi\big)\dd V.\nonumber
\end{align}
The tests vanish near the boundary, so moving the Laplacian onto $b^{ab}$ proves \eqref{angle:ric} by \eqref{vh:errors}.

Choose $\varphi\ge0$ equal to one on $[-1/2,2L^2]$. Contract \eqref{angle:proj} with $\Ric$. The adjugate term is bounded by $C\sum_i\Ric(Y_i,Y_i)$ by positivity and boundedness of $G$. Thus \eqref{angle:ric} and \eqref{vh:errors} give
\begin{align}
 \int_{B_x(1)}(\det G)R\dd V\le C D.\nonumber
\end{align}
On $\{B>\sigma I/4\}$ the change of gradient family has bounded inverse, so $\det G\ge c(n,L,v_0,\sigma)>0$. This proves \eqref{vh:last}.

\subsection*{Construction of the last two directions}
Fix $o\in B_x(\lambda/2)$ and use Section~\ref{forms} at scale $\lambda/4$ to obtain an oriented domain $\mathcal O\subset B_x(b_0)$. In this paragraph and below we keep the original unit scale, absorbing factors depending on the fixed $\lambda$ into the constants. Take a smooth function $0\le\chi\le1$ of $B$ equal to one for $B\ge \sigma I/2$ and supported in $B>\sigma I/4$ on the bounded range in use, by convolution in the matrix entries. Then
\begin{align}
 \Vol\{\chi\ne1\}+\int_{\mathcal O}|\nabla\chi|^2\dd V\le CD,\label{vh:cut}
\end{align}
where the set is restricted to $\mathcal O$. Indeed \eqref{vh:rank} bounds the volume, and $|\nabla B|\le C\big(1+\sum_i|\nabla^2h_i-g|\big)$, so \eqref{vh:hess} bounds the derivative on the transition set.

On $B>\sigma I/4$ apply Gram--Schmidt to $\nabla(h_i-h_{n-1})$, $1\le i\le m=n-2$, obtaining orthonormal fields $e_i$. Let $P$ denote projection onto their orthogonal complement, and set
\begin{align}
 W=P\nabla h_{n-1},\qquad v=|W|,\qquad e=W/v.\nonumber
\end{align}
Let $e'$ complete $e_1,\ldots,e_m,e$ to a positive orthonormal frame. All normalizing lengths are bounded below by a positive constant depending on $n,\sigma$, by applying the lower bound on $B$ to the fixed invertible change from the $h_i$ to the differences and $h_{n-1}$. Write $F=\sum_i|\nabla^2h_i-g|$. Since the metric terms in the Hessians of the differences cancel,
\begin{align}
 \sum_{i=1}^m|\nabla e_i|+|\nabla P|+|\nabla W-P|\le C F.\nonumber
\end{align}
The last estimate follows by differentiating $P\nabla h_{n-1}$. Denote metric duals by a superscript $\flat$ and put $\beta_0=(e')^\flat/v$. Differentiation gives
\begin{align}
 |dv-e^\flat|+|\nabla e-\beta_0\otimes e'|+|\nabla e'+\beta_0\otimes e|\le C F.\nonumber
\end{align}
Consequently
\begin{align}
 \left|\nabla\beta_0+\frac{(e')^\flat\otimes e^\flat+e^\flat\otimes(e')^\flat}{v^2}\right|\le C F.\nonumber
\end{align}
The numerator is symmetric, so $|d\beta_0|\le CF$. Extend $\chi\beta_0$ by zero. By \eqref{vh:cut} and \eqref{vh:primitive} there is a smooth function $\theta$ with
\begin{align}
 \int_{\mathcal O}|\chi\beta_0-d\theta|^2\dd V\le C D.\nonumber
\end{align}

Let $\alpha_i$ be the metric duals, in order, of the fields
\begin{align}
 \chi e_1,\ldots,\chi e_m,\qquad \chi(\cos\theta\,e-\sin\theta\,e'),\qquad \chi(\sin\theta\,e+\cos\theta\,e').\nonumber
\end{align}
They extend smoothly by zero. We have
\begin{align}
 \langle\alpha_i,\alpha_j\rangle=\chi^2\delta_{ij},\qquad \sum_i\int_{\mathcal O}|\nabla\alpha_i|^2\dd V\le CD.\label{vh:frame}
\end{align}
Indeed differentiation of the rotation leaves terms bounded by $C(|\nabla\chi|+F+\chi|\beta_0-d\theta|)$. Replacing $\beta_0$ by $\chi\beta_0$ in the last difference costs at most $CD$ in squared integral since $\beta_0$ is bounded where the frame is used and \eqref{vh:cut} holds.

For each $\alpha_i$ the integral of $\Ric(\alpha_i^\sharp,\alpha_i^\sharp)$ on $\mathcal O$ is at most $CD$ by \eqref{vh:last}, since $|\alpha_i|\le1$ and the support lies where $B>\sigma I/4$. Apply \eqref{vh:approx} to all $\alpha_i$ to obtain harmonic functions $u_i$. Putting $l=\lambda/1600$, the gradient bounds and \eqref{vh:cut}--\eqref{vh:frame} imply, with $Q$ their Gram matrix,
\begin{align}
 \int_{B_o(l)}|Q-I|^2\dd V\le C\int_{\mathcal O}\left(\sum_i|du_i-\alpha_i|^2+(1-\chi^2)^2\right)\dd V\le CD.\nonumber
\end{align}
Positivity bounds $\Ric(\nabla u_i,\nabla u_i)$ by twice the sum of the Ricci contractions of $\alpha_i$ and $du_i-\alpha_i$. Thus \eqref{vh:approx} gives $\mathcal A(u)(B_o(l))\le CD$. The mean Gram matrix is at least $I/2$ for sufficiently small $D$ by the displayed inequality and the fixed volume lower bound. Hence $E(B_o(l))\le CD$ by \eqref{loc:test}. Theorem~\ref{loc:thm} bounds the scalar integral on $B_o(cl)$ by $CD$. A maximal $cl$-separated set in $B_x(\lambda/2)$ has bounded cardinality by volume comparison, and its $cl$-balls cover. This proves Proposition~\ref{vh:main}. \hfill$\square$

\section{Proof of Theorem~\ref{main:thm}}\label{global}
Suppose Theorem~\ref{main:thm} fails. We first select a ball and a subset carrying a large scalar integral on which each volume ratio stays in the same short interval over a range of radii depending on the point.

\subsection*{Choice of the volume interval}
On $B_p(3/2)$ the hypotheses of Theorem~\ref{main:thm} give a uniform lower bound $\tau_0>0$ for $\Theta_y(t)$, $0<t\le1/8$. Indeed propagate the lower bound on $B_p(1/16)$ along a minimizing segment by at most $24$ steps of length at most $1/16$, losing at most $2^n$ per step by comparison on double balls. Adjust the constant for radii up to $1/8$.

Fix a large integer $i$. For each pointed manifold in Theorem~\ref{main:thm} and each threshold $a$ set
\begin{align}
 M_i(a)=\sup_{x,r}r^{-m}\int_{B_x(r)\cap\{\Theta_y(ir)\ge a\}} R(y)\dd V_y,\label{gl:max}
\end{align}
where $d_p(x)<3/2$ and $0<r\le(3/2-d_p(x))/(20i)$. This number is finite on each manifold by smoothness and compactness. Its supremum over the class at $\tau_0$ is infinite by covering $B_p(1)$ by boundedly many balls of radius $1/(100i)$ for each fixed $i$. The covering bound follows by separation and comparison. At $a=1-\epsilon(n)$ from Theorem~\ref{loc:thm} the supremum is uniformly bounded for large $i$. Indeed, if $y\in B_x(r)$ satisfies $\Theta_y(ir)\ge 1-\epsilon(n)$, use $16r/c\le ir$ as length unit. By comparison the hypotheses of Theorem~\ref{loc:thm} hold at $y$. By \eqref{hp:linear} and \eqref{loc:test}, the minimum on the radius-$1/8$ ball in these units is bounded by $C(n)$, decreasing $\epsilon(n)$ so that the mean Gram matrix is at least $I/2$. Returning to the original units gives $\int_{B_y(2r)}R\dd V\le C(n)r^m$, and $B_x(r)\subset B_y(2r)$. The required double ball lies in $B_p(2)$.

Decrease $\tau_0$ if needed. Subdivide $[\tau_0,1-\epsilon(n)]$ into $i$ equal intervals of length $\epsilon_i$. Choose consecutive endpoints $\tau_i,\tau_i+\epsilon_i$ at which the class suprema are infinite and finite, respectively. Denote the second supremum by $C_i$. Choose a manifold with
\begin{align}
 M=M_i(\tau_i)> i^6(1+C_i)\nonumber
\end{align}
and a ball in \eqref{gl:max} giving at least $M/2$. Rescale by its radius and denote the resulting ball by $B_o(1)$. In these units let $\nu$ be $M^{-1}R\,dV$ on $\{y\in B_o(1):\Theta_y(i)\ge\tau_i\}$ and zero elsewhere. Its mass lies in $[1/2,1]$. For all large $i$,
\begin{align}
 \nu(B_y(t))\le t^m\qquad(y\in B_o(3),\ 0<t\le1/2).\label{gl:growth}
\end{align}
Indeed $3/2-d_p(y)$ in the original metric is at least $20i-3$ times the chosen radius. Thus the radius restriction holds, and $\Theta_z(it)\ge\Theta_z(i)$ for $z\in B_o(1)$. Ricci curvature is nonnegative on $B_o(2i)$ and the volume ratios at centers in any fixed bounded region and at all fixed bounded radii are bounded below uniformly for large $i$, by the choice of scales and the bound $\tau_0$.

For $y\in B_o(1)$ with $\Theta_y(i)\ge\tau_i$ define
\begin{align}
 s_y=\max\{0<t\le i:\Theta_y(t)\ge \tau_i+\epsilon_i\}.\nonumber
\end{align}
This is positive and Borel by continuity and monotonicity, and bounded below on each individual ball by smoothness on compact sets. For $0<t\le1$ and $x\in B_o(1)$ we have
\begin{align}
 \nu(B_x(t)\cap\{s_y\ge t\})\le C(n,v)i^2(C_i/M)t^m.\label{gl:better}
\end{align}
In fact cover this ball by at most $C i^n$ balls of radius $t/i$ using comparison, then use \eqref{gl:max} at the higher endpoint on each. The centers can be taken in $B_o(2)$, so the radius restrictions hold. Cover $B_o(1)$ by at most $C i^n$ balls of radius $1/i$. Equation \eqref{gl:better} bounds the mass with $s_y\ge1/i$ by $C i^4 C_i/M$. This tends to zero by the choice of $M$. Restrict $\nu$ to the remaining set $S$ and continue to denote it by $\nu$. For $y\in S$, continuity and $s_y<i$ imply $\Theta_y(s_y)=\tau_i+\epsilon_i$. Thus $\nu(S)\ge1/3$ and
\begin{align}
 \tau_i\le\Theta_y(t)\le \tau_i+\epsilon_i\le1-\epsilon(n)\qquad(y\in S,\ s_y\le t\le i).\label{gl:window}
\end{align}

We will also use this estimate down to any fixed fraction of $s_y$, with an error tending to zero. For $0<t<s$ with $\Ric\ge0$ on $B_y(2s)$ one has
\begin{align}
 \Theta_y(t)-\Theta_y(s)\le\frac{(s/t)^n-1}{1-2^{-n}}\big(\Theta_y(s)-\Theta_y(2s)\big).\label{gl:extend}
\end{align}
This follows from \eqref{pre:mass} by bounding $\sigma_y(B_y(u))$ above by its value at $s$ on $[t,s]$ and below by the same value on $[s,2s]$.

\subsection*{Harmonic functions on the selected ball}
Fix $B$ as in Section~\ref{loc:new}, increasing it to at least $200$ if needed. On the unit scale every point of $S$ has drop at most $\epsilon_i$ in Section~\ref{prep:centers}. By \eqref{gl:growth} and $\nu(S)\ge1/3$, a maximal $\theta$-separated subset has at least $c\theta^{-m}$ points. Fix $\theta$ sufficiently small both for this count to exceed $C(n)\theta^{1-m}$ in the selection argument and for Theorem~\ref{tr:thm} with the dimensional $C_*$ of Section~\ref{loc:new}. Applying \eqref{p:matrix} and \eqref{vh:hess} as after \eqref{loc:sumdrop} gives $m$ harmonic functions $u=(u_1,\ldots,u_m)$, normalized to have identity mean Gram matrix on $B_o(B/2)$. Subtract their central values. With $Q_u$ their Gram matrix we have
\begin{align}
 \sup_{B_o(B)}|du|\le C,\qquad \mathcal A(u)(B_o(B))+\int_{B_o(B/2)}|Q_u-I|^2\dd V\le C\epsilon_i.\label{gl:initial}
\end{align}
Indeed the energy bound follows from \eqref{vh:hess}, and the Gram bound follows from \eqref{pre:poin}.

We next show that for a fixed small $\rho>0$,
\begin{align}
 \lim_{i\to\infty}\int_S\int_{s_y}^{\rho}\mathcal A(u)(B_y(t))\frac{dt}{t^{m+1}}\dd\nu(y)=0.\label{gl:integral}
\end{align}
Use Theorem~\ref{tr:thm} on $X=B_o(2)$ with $\mu=\mathcal A(u)|_X$, $A=10B$, $r_0=\rho$ and $\nu_j=\nu|_{\{s_y\le r_j\}}$. Choose $\rho$ so that $2000B\rho<1/4$. The growth bounds hold with $\delta=1$ by \eqref{gl:growth} and \eqref{loc:newton}.

Use the first alternative of Theorem~\ref{tr:thm} whenever possible. For a thick piece $Q$ at level $j$ take $x_Q\in Q\cap S$ with $s_{x_Q}\le r_j$. Thus $B_{x_Q}(2000Br_j)\subset X$. Use $\nu_j$ in \eqref{loc:drop} and in the test for concentration on the children of $Q$. Select the points only among points of $Q\cap S$ with $s_y\le r_j$, a set of full $\nu_j$-measure in $Q$. By \eqref{gl:window} and bounded multiplicity of the intervals in logarithmic scale,
\begin{align}
 D_Q\le\epsilon_i,\qquad \sum_{Q\ {\rm thick}}\nu_j(Q)D_Q\le C\epsilon_i\nu(S),\label{gl:drops}
\end{align}
where $j$ in the sum is the level of $Q$. The argument for \eqref{loc:centers} applies on each such piece with this measure and the uniform lower volume bound.

Use the comparison with a fixed tuple in Section~\ref{loc:new}, now with $w=u$. We verify the sole estimate there requiring a new argument, namely
\begin{align}
 a_l^2\nu_j(Q)\le C\big(\mu(B_Q)+D_Qr_Q^m\big)\nonumber
\end{align}
for each residual $T_l$ with mean squared gradient $a_l^2$. In fact there is a uniform positive lower bound for the rescaled integral of the squared Hessians of any $n-1$ harmonic functions on $B_{x_Q}(Br_Q)$ with identity mean Gram matrix on the concentric half ball. To see this, use units $r_Q$ and divide the functions by $r_Q$. If the rescaled integral of the squared Hessians is $D$, \eqref{hp:normalized} bounds the squared Gram error in $L^2(B_{x_Q}(B/4))$ by $CD$. As $B/4\ge10$ and $D_{x_Q}\le\epsilon_i$ by \eqref{gl:window}, Lemma~\ref{p:parity} with $\varepsilon=\epsilon(n)/2$ precludes small $D$ for large $i$.

Apply this lower bound when $a_l>0$ to $h_1,\ldots,h_m,T_l/a_l$ from \eqref{loc:centers} and the comparison argument. As in \eqref{loc:angle}, the integral is at most $C(1+a_l^{-2})(r_Q^{-m}\mu(B_Q)+D_Q)$. Since $a_l$ is bounded and $\nu_j(Q)\le C r_Q^m$, this proves the desired estimate. The case $a_l=0$ is immediate. Equation \eqref{loc:residual} and the same decomposition of $\mu|_Q$ prove \eqref{tr:hyp}. Thus \eqref{tr:conclusion}, \eqref{gl:initial} and \eqref{gl:drops} bound the sum by $C(\epsilon_i+\sqrt{\epsilon_i})$. On $r_{j+1}<t\le r_j$ with $t\ge s_y$ the point is counted by $\nu_j$, and the inner integral on this interval is at most $(\theta^{-m}-1)r_j^{-m}\mu(B_y(r_j))/m$. This proves \eqref{gl:integral}.

\subsection*{Distances at and above the selected radii}
By \eqref{gl:integral} choose a Borel subset $G\subset S$ of mass at least $1/4$ on which the inner integral tends uniformly to zero, using Markov's inequality with threshold $1/i$ plus the square root of the double integral. It follows that, uniformly for $z\in G$ and $s_z\le t\le\rho/4$,
\begin{align}
 t^{-m}\mathcal A(u)(B_z(2t))+\fint_{B_z(t)}|Q_u-I|^2\dd V\longrightarrow0.\label{gl:scales}
\end{align}
For the first term integrate on $[2t,4t]$. For the second, \eqref{loc:variation} from $t$ to $\rho$ and \eqref{gl:window} show that $F_t(Q_u)-F_t(I)$ tends to zero, since this holds at $\rho$ by \eqref{gl:initial}. Divide by $F_t(1)=\Theta_z(t)\ge \tau_0$ to control the mean. By \eqref{pre:poin} the mean squared oscillation is bounded by
\begin{align}
 C t^{2-n}\int_{B_z(2t)} |du|^2|\nabla^2u|^2\dd V\le C t^{-m}\mathcal A(u)(B_z(2t)).\nonumber
\end{align}
By containment and comparison, the same vanishing holds when the lower endpoint is replaced by any fixed positive multiple of $s_z$, using a larger concentric ball in \eqref{gl:scales}. For radii bounded away from zero within $B_o(B/2)$ use \eqref{gl:initial}.

Here are the precise consequences under rescaling. Let $z\in G$ and $0<r\le 2$ vary along the sequence, with $s_z/r$ bounded. In units $r$, with $u$ scaled as lengths, the gradients remain bounded and
\begin{align}
 \int\left(|Q_u-I|^2+|\nabla^2u|^2\right)\dd V\longrightarrow0\label{gl:gram}
\end{align}
on every fixed bounded ball about $z$ if $r\to0$, and on $B_z(20)$ in the new units in all cases. For a fixed radius $l\ge 1$ in the new units use \eqref{gl:scales} when $lr\le\rho/4$, and \eqref{gl:initial} otherwise provided $B_z(lr)\subset B_o(B/2)$. The latter inclusion holds for $l=20$ and $r\le2$. For such a point $z$ its volume ratios at all fixed positive radii in the new units differ from $\tau_i$ by quantities tending to zero, by \eqref{gl:window} and \eqref{gl:extend}. In particular Section~\ref{prep:centers} applies. For any two such points $z,w$ within distance two of each other in the new units,
\begin{align}
 d(z,w)^2-|u(z)-u(w)|^2\longrightarrow0.\label{gl:isometry}
\end{align}
Indeed on $B_z(10)$ the Gram matrix of $(u,H_w-H_z)$ differs in $L^2$ by a quantity tending to zero from
\begin{align}
 \begin{pmatrix} I&u(z)-u(w)\\ (u(z)-u(w))^t&d(z,w)^2\end{pmatrix}\nonumber
\end{align}
by \eqref{gl:gram}, \eqref{p:mixed} and \eqref{p:distance}. The least eigenvalue of the mean Gram matrix tends to zero. If it were at least a fixed positive number, multiplication by its inverse square root would give bounded gradients, arbitrarily small Gram error and arbitrarily small squared Hessian integral by \eqref{vh:hess} and \eqref{gl:gram}. Lemma~\ref{p:parity} would contradict \eqref{gl:window} and \eqref{gl:extend} at $z$. The matrices are bounded, so the determinant of the displayed matrix tends to zero, which gives \eqref{gl:isometry}. Taking $r=d(z,w)$ shows that in the units of $B_o(1)$, for all sufficiently large $i$,
\begin{align}
 d(z,w)\le 2|u(z)-u(w)|+s_z+s_w\qquad(z,w\in G).\label{gl:inverse}
\end{align}
Indeed a violating sequence has both selected radii at most the distance and contradicts \eqref{gl:isometry}.

\subsection*{Selection of the centers}
For $y\in B_o(2)$ and $a\in\mathbb R^m$ define
\begin{align}
 d_*(y)=\inf_{z\in G}(s_z+d(y,z)),\qquad \ell(a)=\inf_{z\in G}(s_z+|a-u(z)|).\nonumber
\end{align}
Both functions are $1$-Lipschitz and positive, since the $s_z$ have a positive lower bound on each individual manifold. On $G$ one has $d_*(z)\le s_z<1/i$. Fix a Borel choice $z(a)\in G$ satisfying
\begin{align}
 s_{z(a)}+|a-u(z(a))|\le2\ell(a).\label{gl:choice}
\end{align}
Indeed, choose a countable dense subset of $\{(u(z),s_z):z\in G\}$ and a preimage in $G$ for each of its elements. The infimum defining $\ell$ is unchanged on this sequence. Since $\ell>0$, the first preimage satisfying \eqref{gl:choice} exists and depends measurably on $a$.

Consider all $y\in B_o(2)$ with $r=d_*(y)<2/i$. Choose $w\in G$ with $s_w+d(w,y)\le2r$. Applying \eqref{gl:inverse} to $w,z$ and using the gradient bound along minimizing segments in $B_o(4)$ gives
\begin{align}
 d(y,z)\le C r+2|u(y)-u(z)|+s_z\qquad(z\in G).\label{gl:near}
\end{align}
For two such centers $y,y'$, apply \eqref{gl:near} to the point $w'$ chosen for $y'$. Since $s_{w'}+d(w',y')\le2d_*(y')$, we obtain
\begin{align}
 d(y,y')\le C(d_*(y)+d_*(y'))+2|u(y)-u(y')|.\label{gl:mult}
\end{align}

Fix $0<\kappa<1/64$ with $6\kappa\sqrt m\le1/2$. Take the $m+1$ Euclidean balls of radius $\kappa r$ about $u(y)$ and $u(y)+r e_j$, $1\le j\le m$, where the $e_j$ are the coordinate vectors. Choose $a_j$ in these balls, numbering the central one by zero, and put $p_j=z(a_j)$. First suppose
\begin{align}
 \ell(a_j)<\kappa r\qquad(0\le j\le m).\label{gl:full}
\end{align}
Then \eqref{gl:choice} gives $s_{p_j}+|a_j-u(p_j)|<2\kappa r$. Using $r=d_*(y)\le s_{p_j}+d(y,p_j)$ for the lower distance bound and \eqref{gl:near} for the upper bound gives
\begin{align}
 s_{p_j}<2\kappa r,\qquad (1-2\kappa)r<d(y,p_j)\le C r.\label{gl:far}
\end{align}

\subsection*{Verification of the distance criterion}
Work in units $r$, scaling $u$ as lengths and translating so $u(y)=0$. Choose $L\ge100n$ larger than the bound in \eqref{gl:far} in these units. The point $w$ in \eqref{gl:near} has $s_w\le2r$ in the original units, so \eqref{gl:gram} holds on every fixed ball about $y$ in the new units. The volume ratios at the $p_j$ at every fixed positive radius in these units differ from $\tau_i$ by quantities tending uniformly to zero, by \eqref{gl:window}, \eqref{gl:extend} and $s_{p_j}<2\kappa r$. Thus the sum in \eqref{centers:local} tends to zero. Here the index of the sequence is $i$ and the selected points are indexed from $0$ to $m$.

Write $v_j=u(p_j)$, so $|v_0|\le3\kappa$ and $|v_j-e_j|\le3\kappa$ for $j\ge1$. Applying \eqref{gl:isometry} in units of a fixed large multiple of $r$ to bring the distances below two gives
\begin{align}
 d(p_j,p_l)^2-|v_j-v_l|^2\longrightarrow0.\nonumber
\end{align}
We claim that
\begin{align}
 d(y,p_j)^2-d(y,p_0)^2-|v_j|^2+|v_0|^2\longrightarrow0.\label{gl:matrix}
\end{align}
Take the replacements of Section~\ref{prep:centers} at $y$ with parameter $L$. On $B_y(2L)$ we have
\begin{align}
 \int|\nabla(H_{p_j}-H_{p_0})-\textstyle\sum_a(v_0-v_j)_a\nabla u_a|^2\dd V\longrightarrow0.\nonumber
\end{align}
Indeed the squared lengths of both vectors differ from $|v_j-v_0|^2$ by terms tending to zero in $L^1$ by \eqref{p:distance} and \eqref{gl:gram}. Their inner product has the same property by subtracting \eqref{p:mixed} at $p_0$ from that at $p_j$. By \eqref{pre:poin} the function $H_{p_j}-H_{p_0}-(v_0-v_j)\cdot u$ differs from its mean by a quantity tending to zero in $L^2$. Its oscillation on $B_y(3L/2)$ tends to zero by the gradient bound and the lower volume bounds at each fixed small radius. Compare its values at $y$ and $p_0$ and use \eqref{p:eik} and the preceding pairwise distance estimate to obtain \eqref{gl:matrix}.

The matrix in \eqref{centers:ind} at $y$ therefore differs by a quantity tending to zero from
\begin{align}
 \big(v_j\cdot v_l+d(y,p_0)^2-|v_0|^2\big)_{j,l=0}^m.\nonumber
\end{align}
Its quadratic form is $|\sum_j\xi_j v_j|^2+(d(y,p_0)^2-|v_0|^2)(\sum_j\xi_j)^2$. The second coefficient is at least $1/2$ by \eqref{gl:far}. The matrix of columns $v_j-v_0$ for $1\le j\le m$ differs from $I$ by at most $6\kappa\sqrt m\le1/2$. Thus the form controls $|\sum_j\xi_j|^2$, then $|\sum_{j=1}^m \xi_j(v_j-v_0)|^2$ and hence $|\xi|^2$. This proves \eqref{centers:ind} for a fixed $\sigma>0$ at large indices. All estimates hold uniformly over choices satisfying \eqref{gl:full}. Use the fixed $\lambda$ of Proposition~\ref{vh:main} for these parameters and the uniform lower volume bound.

\subsection*{Summation}
For every $y\in B_o(2)$ with $r=d_*(y)<2/i$, we claim that with $A=1000L$,
\begin{align}
 &\nu(G\cap B_y(\lambda r/2))\nonumber\\
 &\quad\le\frac{C}{M}\int_{|a-u(y)|<2r}\left[\Theta_{z(a)}(r/A)-\Theta_{z(a)}(Ar)+i^2 C_i\mathbf 1_{\{\ell(a)\ge\kappa r\}}\right]\dd a.\label{gl:sum}
\end{align}
For any tuple satisfying \eqref{gl:full}, Proposition~\ref{vh:main} at radius $r$ bounds the left side by $Cr^m/M$ times the sum of the $m+1$ volume differences at the selected points. All required enlargements lie in $B_o(2i)$ for large $i$.

If \eqref{gl:full} fails, the left side is at most $Ci^2 C_i r^m/M$. Indeed, if the intersection is nonempty, take $z_0$ in it. Every point $z$ of the intersection satisfies $d(z,z_0)<\lambda r<r/2$ and $s_z\ge d_*(z)\ge(1-\lambda/2)r$. Apply \eqref{gl:better} at $z_0\in B_o(1)$ with $t=r/2$. In this case at least one of the $m+1$ indicators is one.

Thus for every tuple the left side is bounded by $Cr^m/M$ times the sum of the bracketed expressions at $a_0,\ldots,a_m$. Average over the product of the $m+1$ Euclidean balls using normalized Lebesgue measures. For each summand the factor $r^m$ cancels against the factor $r^m$ in the volume $\omega_m(\kappa r)^m$ of its parameter ball. Enlarging these balls to $|a-u(y)|<2r$ proves \eqref{gl:sum}.

Integrate \eqref{gl:sum} over the indicated centers against $d_*(y)^{-n}\dd V_y$. The integral on the left is at least $c\nu(G)$. Indeed for $z\in G$ every $y\in B_z(\lambda d_*(z)/4)$ lies in $B_o(2)$ and satisfies
\begin{align}
 d_*(z)/2<d_*(y)<2d_*(z)<2/i,\qquad z\in B_y(\lambda d_*(y)/2).\nonumber
\end{align}
The volume of this ball about $z$ is at least $c d_*(z)^n$ by comparison. The lower bound follows by Tonelli.

For fixed $a$ and $0<q\le Q$, over the same centers we have
\begin{align}
 \int_{|a-u(y)|<2d_*(y),\ q\le d_*(y)\le Q}d_*(y)^{-n}\dd V_y\le C(1+\log(Q/q)).\nonumber
\end{align}
Indeed the set with $|a-u(y)|<2d_*(y)$ and $s\le d_*(y)\le2s$ has diameter at most $Cs$ by \eqref{gl:mult}. Its weighted volume is at most $C$ by volume comparison, since nonemptiness forces $s<2/i$. Integrate this bound against $\dd s/s$ over $[q/2,Q]$. Each radius in $[q,Q]$ is counted over an interval of logarithmic length $\log2$.

If $|a-u(y)|<2r$, the point $w$ used in \eqref{gl:near} gives $\ell(a)\le s_w+|a-u(w)|\le Cr$. Thus the indicator in \eqref{gl:sum} contributes only for $\ell(a)/C\le r\le\ell(a)/\kappa$, and its weighted integral is bounded. For fixed $a$, express the volume difference by \eqref{loc:volume}. Each integration radius $t$ occurs only for $t/A\le r\le At$, again a range of bounded logarithmic length. The center $z(a)$ is fixed, and the total decrease of $\Theta_{z(a)}$ over $0<t<2A/i$ is at most one. Hence Tonelli gives the same bound for the weighted integral of the volume difference.

The parameter $a$ ranges in a fixed bounded region since $u(o)=0$ and $|du|$ is bounded. The integrands in \eqref{gl:sum} are Borel by the choice of $z(a)$ and continuity of the volume ratios at positive radii. Another application of Tonelli gives
\begin{align}
 \tfrac14\le\nu(G)\le C(1+i^2 C_i)/M\longrightarrow0,\nonumber
\end{align}
a contradiction. This proves Theorem~\ref{main:thm}. \hfill$\square$

\section{The volume deficit and the scalar integral}\label{wave:section}

The pointwise comparison \eqref{vol:inside} ensures almost maximal volume on the balls needed in Theorem~\ref{loc:thm}. To sum the local estimates we use an integral bound for the volume deficits as the center varies.

\begin{lemma}\label{wave:lemma}
Suppose $\Ric\ge0$ on $B_o(1)$. Put $\rho(x)=1-d_o(x)$. Then
\begin{align}
 \int_{B_o(1)}d_o^{2-n}\rho^{(n-3)/2}\big(1-\Theta_x(\rho(x))\big)\dd V_x\le \frac{4n(n-2)\omega_n}{n^2-1}\big(1-\Theta_o(1)\big).\label{wave:mean}
\end{align}
\end{lemma}

\begin{proof}
For $0<t<\rho(x)$ set $u(x,t)=1-\Theta_x(t)$. We first prove in distributions that
\begin{align}
 u_{tt}+\frac{n+1}{t}u_t-\Delta_x u\ge0.\label{wave:pde}
\end{align}
Write $V(x,t)=\Vol B_x(t)$. Approximate its defining indicator by $\psi(t-d_z(x))$, where $\psi$ is smooth, nondecreasing, zero through zero and one from $\varepsilon$ onwards. On compact subsets of the indicated region take $\varepsilon$ smaller than half the minimum of $t$. On the support of $\psi'$ all minimizing segments from $z$ to $x$ stay in $B_o(1)$ and $d_z(x)>t/2$. Thus by \eqref{pre:mass} and $|\nabla d_z|=1$ almost everywhere,
\begin{align}
 \Delta_x\psi(t-d_z)\ge\psi''(t-d_z)-\frac{n-1}{d_z}\psi'(t-d_z).\nonumber
\end{align}
Integrate in $z$ and let $\varepsilon\downarrow0$. The integral of $\psi'$ converges distributionally to $V_t$. Replacing $1/d_z$ by $1/t$ costs at most $C\varepsilon$ times this nonnegative approximating measure on each compact set. The integral of $\psi''$ converges to $V_{tt}$. Hence $\Delta_x V\ge V_{tt}-(n-1)V_t/t$, which gives \eqref{wave:pde} upon substituting $V=\omega_n t^n(1-u)$.

Let $q=(n+1)/2$ and $U=t^q u$. By comparison $0\le U\le t^q$ and $U$ is nondecreasing in $t$. Direct differentiation in \eqref{wave:pde} gives
\begin{align}
 U_{tt}-\Delta_x U\ge q(q-1)t^{-2}U.\label{wave:positive}
\end{align}
Extend $U$ and the right side of \eqref{wave:positive} by zero to $t\le0$. For $0<t<\rho(x)$, ball inclusions and polar comparison give
\begin{align}
 |V(y,s)-V(x,t)|\le C(n)t^{n-1}\big(d(x,y)+|s-t|\big)\nonumber
\end{align}
when $d(x,y)+|s-t|<\min\{t/2,\rho(x)-t\}$. Indeed, the difference is bounded by the volume of the annulus about $x$ with radii $t\pm(d(x,y)+|s-t|)$. Thus $U$ is locally Lipschitz with $|U_t|+|\nabla_xU|\le C(n)t^{q-1}$ almost everywhere for $t>0$. Since $0\le U\le t^q$, the extension is locally Lipschitz and satisfies \eqref{wave:positive} on $x\in B_o(1)$, $t<\rho(x)$. To see this, multiply a nonnegative smooth test by a smooth cutoff vanishing through $\tau$ and equal to one from $2\tau$ onwards, with derivative bounded by $C/\tau$. In the weak inequality with one derivative on the test, the cutoff derivative contributes at most $C\tau^{q-1}$. All other terms pass to the limit by dominated convergence since $q\ge2$.

Fix a nonnegative $h\in C_c^\infty((0,1))$ of integral one. Write $r=d_o(x)$ and evaluate $h,h',h''$ at $\rho(x)-t$. Put
\begin{align}
 W(x)&=\int_0^\rho Uh\dd t,\nonumber\\
 Z(x)&=\int_0^\rho Uh'\dd t=\int_0^\rho U_t h\dd t\ge q\int_0^\rho t^{q-1}u h\dd t.\nonumber
\end{align}
Here $U(x,0)=0$, $h(0)=0$ and $u$ is nondecreasing in $t$ by comparison. The functions $W,Z$ are nonnegative, Lipschitz and vanish near $r=1$. With $\partial_r=\langle\nabla r,\nabla\,\cdot\,\rangle$, differentiation gives almost everywhere
\begin{align}
 \partial_r W&=\int_0^\rho h\,\partial_r U\dd t-Z,\nonumber\\
 \partial_r Z&=\int_0^\rho (h'\partial_r U-h''U)\dd t.\nonumber
\end{align}

Test \eqref{wave:positive} with $r^{2-n}h$. More precisely, if $\operatorname{supp}h\subset[b,1)$ with $b>0$, insert a smooth nonnegative cutoff in time equal to one for $t\ge0$ and zero for $t\le-b/2$. The product has compact support in $r<1$, $t<\rho(x)$ and the added cutoff contributes nothing since $U$ vanishes for $t\le0$. The test belongs to $W^{1,1}$ since $r^{2-n}$ and $r^{1-n}$ are locally integrable by polar comparison. Replacing $r^{2-n}$ by $\max\{r,\eta\}^{2-n}$ gives convergence in $W^{1,1}$ as $\eta\downarrow0$. Nonnegative smooth approximations then follow by local mollification and a partition of unity. This suffices in the weak inequality since the first derivatives of $U$ and the right side of \eqref{wave:positive} are locally bounded.

Integrate twice in time and once in space. The terms containing $h''$ and $h'\partial_r U$ combine into $-\partial_r Z$, giving
\begin{align}
 &q(q-1)\int_{B_o(1)}r^{2-n}\int_0^\rho t^{q-2}u h\dd t\dd V\nonumber\\
 &\quad\le\int_{B_o(1)}\left((2-n)r^{1-n}(\partial_r W+Z)-r^{2-n}\partial_r Z\right)\dd V\nonumber\\
 &\quad=\int_{S_oM}\int_0^1\left(-\partial_r\big((n-2)W+rZ\big)-(n-3)Z\right)r^{1-n}J_o\dd r\dd\theta.\nonumber
\end{align}
Here $J_o$ is extended by zero beyond the cut time. Along almost every ray the functions $W,Z$ are absolutely continuous up to the cut time or radius one, whichever comes first. Their radial derivatives there agree almost everywhere with the displayed derivatives by polar integration. Since $r^{1-n}J_o$ decreases from one and $(n-2)W+rZ\ge0$, integration by parts bounds the contribution of the radial derivative on each ray by $(n-2)W(o)$. The upper endpoint term is nonpositive, including when the ray ends at a cut point.

Move the term involving $(n-3)Z$ to the left and use the lower bound for $Z$. Now take $h$ supported in $(0,\varepsilon)$ and let $\varepsilon\downarrow0$. For $r<1$, the averages of $t^{q-2}u$ and $t^{q-1}u$ tend to their values at $t=\rho$ by continuity of ball volumes. Both averages are at most one. At $o$ we have $W(o)\to 1-\Theta_o(1)$. Since the unit sphere in $T_o M$ has area $n\omega_n$, dominated convergence gives
\begin{align}
 &\int_{B_o(1)}r^{2-n}\rho^{q-2}\left(q(q-1)+q(n-3)\frac{\rho}{r}\right)\big(1-\Theta_x(\rho)\big)\dd V_x\nonumber\\
 &\qquad\le n(n-2)\omega_n\big(1-\Theta_o(1)\big).\nonumber
\end{align}
Dropping the nonnegative second term and using $q(q-1)=(n^2-1)/4$ proves \eqref{wave:mean}.
\end{proof}

\begin{proof}[Proof of Theorem~\ref{main:interior}]
Rescale to $r=1$, write $o=p$, $\delta_o=1-\Theta_o(1)$ and put $q=(n+1)/2$, $\lambda=c/16$ with $c=1/32$ from Theorem~\ref{loc:thm}. We first show that for $a=(1+\alpha)/2$,
\begin{align}
 \int_{B_x(2\lambda s)} R\dd V\le C s^{n-2}\big(1-\Theta_x(s)\big)\quad\left(x\in B_o(a),\ 0<s\le\rho(x)/2\right).\label{vol:local}
\end{align}
If $1-\Theta_x(s)$ is sufficiently small in terms of $n$, apply \eqref{hp:linear} at $x$ in units $s$. The required double ball is in $B_o(1)$. The resulting tuple has mean Gram matrix at least $I/2$ on the ball of radius $1/8$ in these units by Cauchy--Schwarz and comparison. Thus \eqref{loc:test} bounds $E$ on this ball by $C(n)(1-\Theta_x(s))$. Theorem~\ref{loc:thm} gives \eqref{vol:local} with $C=C(n)$. This suffices under the last hypothesis of Theorem~\ref{main:interior}, since \eqref{vol:inside} yields
\begin{align}
 1-\Theta_x(s)\le\delta_o\rho(x)^{-n}\le2^n\epsilon_*(n)\nonumber
\end{align}
and we may choose $\epsilon_*(n)$ sufficiently small.

Under the double ball hypothesis there is a uniform lower bound $\Theta_x(t)\ge 6^{-n}v/\omega_n$ for $x\in B_o(1)$ and $0<t\le1$. In fact, for a midpoint $z$ of a minimizing segment from $o$ to $x$, we have $B_o(1)\subset B_z(3/2)\subset B_o(2)$ and $B_z(1/4)\subset B_x(1)$. Compare first at $z$ and then at $x$. When $1-\Theta_x(s)$ exceeds the dimensional threshold used above, Theorem~\ref{main:thm} at radius $2\lambda s$ gives \eqref{vol:local} with $C=C(n,v)$, since the volume deficit is bounded below.

For $\alpha\le\lambda$ take $x=o$ and $s=\alpha/(2\lambda)$ in \eqref{vol:local}. Since $1-\Theta_o(s)\le\delta_o$ and $\rho\le1$, this proves \eqref{main:weighted}. For $\alpha>\lambda$ take $s=\rho(x)/2$, multiply \eqref{vol:local} by $\rho(x)^{q-n}$ and integrate in $x$. By comparison and Lemma~\ref{wave:lemma}, using $d_o^{2-n}\ge1$,
\begin{align}
 \int_{B_o(a)}\rho(x)^{q-n}\int_{B_x(\lambda\rho(x))}R(y)\dd V_y\dd V_x&\le C\int_{B_o(a)}\rho(x)^{q-2}\big(1-\Theta_x(\rho(x))\big)\dd V_x\nonumber\\
 &\le C\delta_o.\nonumber
\end{align}
For $y\in B_o(\alpha)$ every $x\in B_y(\lambda\rho(y)/2)$ lies in $B_o(a)$, satisfies $\rho(y)/2\le\rho(x)\le2\rho(y)$ and has $y\in B_x(\lambda\rho(x))$. Moreover $\Vol B_y(\lambda\rho(y)/2)\ge C^{-1}\rho(y)^n$ by the preceding volume lower bounds. Thus by Tonelli the coefficient of $R(y)$ is at least $C^{-1}\rho(y)^q$. Since $\alpha>\lambda$ this proves \eqref{main:weighted} after increasing the constant by a dimensional factor. Restricting to $\alpha<1$ and using $\rho\ge1-\alpha$ gives \eqref{main:deficit}. Scaling back completes the proof.
\end{proof}

\newpage
\subsection*{The leading coefficient of the variational bound}
For $B=B_x(t)$ with $\Ric\ge0$ on $2B$, the normalization in \eqref{hp:energy} gives
\begin{align}
 \int_B R\dd V\le E(B)+C(n)t^2\int_B|\Ric|^2\dd V.\label{hp:leading}
\end{align}
The coefficient of $E(B)$ is sharp for this remainder. In fact, for all sufficiently small $t$,
\begin{align}
 \left|E(B_x(t))-\int_{B_x(t)} R\dd V\right|\le C_x t^2\Vol B_x(t),\label{hp:asymptotic}
\end{align}
where $C_x$ may depend on the metric near $x$.

To prove \eqref{hp:leading} take any admissible $u$ of finite energy. For the vectors $\xi$ in the set $\{e_i:1\le i\le n\}\cup\{(e_i+e_j)/\sqrt2:1\le i<j\le n\}$, put $v_\xi=|\nabla(\xi\cdot u)|$. Then
\begin{align}
 \min\{1,|Q-I|\}^2\le C(n)\sum_\xi (v_\xi-1)^2.\nonumber
\end{align}
This is immediate if some $v_\xi>2$, and otherwise follows by polarization and $|v_\xi^2-1|\le3|v_\xi-1|$. Since $(du)^*du$ has the same eigenvalues as $Q$ and $\Ric\ge0$,
\begin{align}
 R-\sum_i\Ric(\nabla u_i,\nabla u_i)\le\sqrt n\,|\Ric|\min\{1,|Q-I|\}.\nonumber
\end{align}
By the full-ball estimate for $v_\xi$ in the proof of \eqref{hp:normalized}, the integral of this difference is bounded above by
\begin{align}
 Ct\left(\int_B|\Ric|^2\dd V\int_B|\nabla^2u|^2\dd V\right)^{1/2}\le\int_B|\nabla^2u|^2\dd V+C(n)t^2\int_B|\Ric|^2\dd V.\nonumber
\end{align}
Taking the infimum gives \eqref{hp:leading}.

For the reverse estimate on small balls use normal coordinates $w_i$ at $x$ on $2B$. The metric there differs from the identity by at most $C_x t^2$ and its first derivatives are bounded by $C_x t$, by Taylor's theorem. In particular $|\nabla^2w_i|+|\Delta w_i|\le C_x t$. Solve $\Delta v_i=-\Delta w_i$ on $2B$ with zero boundary values. Testing with $v_i$ and using the Euclidean Dirichlet Poincar\'e inequality in these coordinates gives
\begin{align}
 \int_{2B}|\nabla v_i|^2\dd V\le C_x t^4\Vol B.\nonumber
\end{align}
Apply \eqref{vh:hodge} to $\zeta\,dv_i$ with $\zeta=1$ on $B$, supported in $2B$, $|\nabla\zeta|\le C/t$. Since $d(dv_i)=0$, this gives
\begin{align}
 \int_B|\nabla^2v_i|^2\dd V\le C\int_{2B}\left(|\Delta w_i|^2+t^{-2}|\nabla v_i|^2\right)\dd V\le C_x t^2\Vol B.\nonumber
\end{align}
For the harmonic functions $w_i+v_i$ the mean absolute Gram error is at most $C_x t^2$ by Cauchy--Schwarz. Their mean Gram matrix thus differs from $I$ by at most $C_x t^2$. Normalizing by its inverse square root and subtracting the central values preserves these estimates with a changed $C_x$. Since $\Ric$ is locally bounded, the integral of the sum of the normalized Ricci contractions differs from $\int_B R\dd V$ by at most $C_x t^2\Vol B$, using $|(du)^*du-I|=|Q-I|$ for the normalized tuple $u$. This proves \eqref{hp:asymptotic} together with \eqref{hp:leading}. In particular
\begin{align}
 \lim_{t\downarrow0}\frac{E(B_x(t))}{\Vol B_x(t)}=R(x).\nonumber
\end{align}
At any point of positive scalar curvature, division of \eqref{hp:leading} by $\Vol B_x(t)$ and passage to the limit preclude any smaller universal leading coefficient.


\begin{thebibliography}{99}
\bibitem{CC} J. Cheeger and T. H. Colding, \emph{Lower bounds on Ricci curvature and the almost rigidity of warped products}, Ann. of Math. (2) \textbf{144} (1996), 189--237.
\bibitem{CJN} J. Cheeger, W. Jiang and A. Naber, \emph{Rectifiability of singular sets of noncollapsed limit spaces with Ricci curvature bounded below}, Ann. of Math. (2) \textbf{193} (2021), 407--538.
\bibitem{CN} J. Cheeger and A. Naber, \emph{Regularity of Einstein manifolds and the codimension $4$ conjecture}, Ann. of Math. (2) \textbf{182} (2015), 1093--1165.
\bibitem{CM} A. Cucinotta and A. Mondino, \emph{On manifolds with almost non-negative Ricci curvature and integrally-positive $k^{\rm th}$-scalar curvature}, Math. Ann. \textbf{394} (2026), Paper No.~49.
\bibitem{HZ} T. Hao and J. Zhu, \emph{A counterexample to Yau's conjectured asymptotic scalar-curvature integral bound}, \mbox{arXiv:2609.06533} (2026).
\bibitem{HH} H. Huang and X.-T. Huang, \emph{Almost splitting maps, transformation theorems and smooth fibration theorems}, Adv. Math. \textbf{457} (2024), Paper No.~109914.
\bibitem{JL} W. Jiang and G. Liu, \emph{An $L^1$ bound for Ricci curvature on K\"ahler manifolds}, \mbox{arXiv:2610.28142v1} (2026).
\bibitem{LS} G. Liu and G. Sz\'ekelyhidi, \emph{Gromov--Hausdorff limits of K\"ahler manifolds with Ricci curvature bounded below}, Geom. Funct. Anal. \textbf{32} (2022), 236--279.
\bibitem{Na} A. Naber, \emph{Conjectures and open questions on the structure and regularity of spaces with lower Ricci curvature bounds}, SIGMA \textbf{16} (2020), Paper No.~104, 8 pp.
\bibitem{SC} L. Saloff-Coste, \emph{Uniformly elliptic operators on Riemannian manifolds}, J. Differential Geom. \textbf{36} (1992), 417--450.
\bibitem{Sm} M. Smith, \emph{Integral Ricci curvature bounds for possibly collapsed spaces with Ricci curvature bounded from below}, Differential Geom. Appl. \textbf{98} (2025), Paper No.~102214.
\bibitem{St} D. Stern, \emph{Scalar curvature and harmonic maps to $S^1$}, J. Differential Geom. \textbf{122} (2022), 259--269.
\bibitem{Xu} G. Xu, \emph{Integral of scalar curvature under volume collapse}, \mbox{arXiv:2609.10160v1} (2026).
\bibitem{Yau} S.-T. Yau, \emph{Open problems in geometry}, in \emph{Chern---A Great Geometer of the Twentieth Century}, International Press, Hong Kong, 1992, 275--319.
\end{thebibliography}
\end{document}